\documentclass[11pt]{article}
\usepackage{amsmath,amssymb,amsthm,color}
\usepackage{graphicx}
\usepackage{enumitem}
\usepackage[margin=1.0in]{geometry}
\newtheorem{theorem}{Theorem}[section]
\newtheorem{remark}[theorem]{Remark}
\newtheorem{lemma}[theorem]{Lemma}
\newtheorem{proposition}[theorem]{Proposition}

\newtheorem{corollary}[theorem]{Corollary}
\newtheorem{hypothesis}[theorem]{Hypothesis}

\date{}

\usepackage[utf8]{inputenc}
\usepackage{mathtools,booktabs,longtable,array,needspace}
\usepackage[hidelinks,hypertexnames=false]{hyperref}
\allowdisplaybreaks[2]
\newcommand{\A}{\mathcal A}
\newcommand{\B}{\mathcal B}
\newcommand{\LL}{\mathcal L}
\newcommand{\R}{\mathbb R}
\newcommand{\N}{\mathbb N}
\newcommand{\Z}{\mathbb Z}
\newcommand{\C}{\mathbb C}
\newcommand{\one}{\mathbf 1}
\newcommand{\E}{\mathbb E_\nu}
\newcommand{\dd}{\,d}
\newcommand{\norm}[1]{\left\lVert #1\right\rVert}

\newcommand{\Lip}{\operatorname{Lip}}
\newcommand{\diam}{\operatorname{diam}}
\newcommand{\supp}{\operatorname{supp}}

\newcommand{\TV}{\mathrm{TV}}
\newcommand{\gmet}{d_{\mathrm g}}

\newcommand{\AP}{\textup{(AP)}}

\title{Fourier Decay for Aperiodic Gibbs Measures Under $C^{1+\epsilon}$ IFS Projection}
\author{Rasiel Chishti}
\date{}
\begin{document}
\maketitle
\begin{abstract}
We prove that derivative-cocycle aperiodicity implies the Rajchman property
for coding-map pushforwards of invariant H\"older Gibbs measures of finite
uniformly contracting $C^{1+\varepsilon}$ interval iterated function systems.
The attractor is assumed non-singleton, and no separation condition is imposed.
This extends the Rajchman conclusion of Algom--Rodriguez Hertz--Wang from
Bernoulli measures to arbitrary invariant symbolic H\"older Gibbs measures.
Exact Gibbs conditioning replaces independence. An outer-word-dependent
inner stopping rule and bounded overlap of logarithmic scale windows reduce
the argument to fixed-bandwidth transfer estimates. The proof requires no
quantitative high-frequency bound, local limit theorem, or renewal theorem.
\end{abstract}
\section{Introduction}
\subsection{Background and the Bernoulli theorem}
For a Borel probability measure $\mu$ on $\mathbb R$, write
\[
 \widehat\mu(\xi)=\int e^{2\pi i\xi x}\,d\mu(x).
\]
The measure is Rajchman if $\widehat\mu(\xi)\to0$ as $|\xi|\to\infty$.
For dynamically defined measures, this qualitative cancellation question
depends on more than the size of the support. Arithmetic relations between
contraction scales can obstruct decay, while suitable non-lattice conditions
allow cancellation even when cylinder images overlap.

Algom, Rodriguez Hertz, and Wang \cite[Theorem 1.1]{ARHW} established a
derivative-cocycle aperiodicity criterion for self-conformal measures of
finite uniformly contracting $C^{1+\varepsilon}$ interval iterated function
systems. Their measures are coding-map pushforwards of Bernoulli product
measures with strictly positive symbol weights. Under their condition
$\Lambda_c=\{0\}$, every such measure is Rajchman. Their theorem also proves
pointwise absolute normality by a separate argument. In
\cite[Section 1.4]{ARHW}, the extension to broader classes of measures is
explicitly left unproved.

In this paper, we extend the \emph{Rajchman conclusion} to
pushforwards of invariant Gibbs measures of arbitrary real symbolic
H\"older potentials. The maps have the same low regularity and may overlap
arbitrarily. The potential may depend on the entire symbolic tail and need
not descend through the coding map. The derivative-cocycle aperiodicity
condition is retained, including its possible unit-modulus eigenvalue.
Thus the extension concerns the measure class rather than a weakening of
the arithmetic hypothesis. 

\subsection{The Gibbs extension and its mechanism}
Let $\Phi=\{f_i\}_{i\in\mathcal A}$ be a finite $C^{1+\varepsilon}$ IFS on
a compact interval, with non-singleton attractor and
$0<r_-\leq |f_i'|\leq r_+<1$. Let $\nu$ be the invariant equilibrium
measure of a real H\"older potential on $\Sigma=\mathcal A^{\mathbb N}$,
and let $\pi$ be the coding map. Our main result,
Theorem~\ref{thm:rajchman}, asserts that $\pi_*\nu$ is Rajchman when the
derivative roof satisfies the aperiodicity condition \AP\ of
Hypothesis~\ref{hyp:AP}. Proposition~\ref{prop:lattice-equivalence}
identifies this condition with exclusion of cohomology to a translated
lattice; the transfer function lives on the symbolic space.

The geometric decomposition and linearization strategy is motivated by
\cite{ARHW}. For Gibbs weights, independence of an initial word and its
tail is unavailable. We replace it by exact conditional kernels and a
uniform estimate for the loss of dependence on remote symbols. A second
issue is that aperiodicity controls each fixed compact frequency interval,
but gives no uniform estimate on intervals growing with the iteration
length. Our proof chooses the inner stopping scale separately for each
outer word. This aligns the effective spatial frequencies while keeping
the scale-testing bandwidth fixed.

The resulting inner cylinders overlap. Their scale windows have bounded
overlap, which controls the smoothing error of the combined test without
paying for every cylinder. The total mass of candidate cylinders is
$O(\sqrt n)$ on a central window, and is balanced by the $O(n^{-1/2})$
fixed-bandwidth transfer integral. We then take the spatial-frequency limit
before increasing the auxiliary cutoff parameters. This order of limits
is essential: the conclusion is qualitative and assigns no logarithmic
or polynomial decay rate.

The spectral ingredients are the Ruelle--Perron--Frobenius theory and
complex transfer-operator methods of \cite{PP,HH}. Their applications,
including the variance calculation and the fixed-bandwidth estimate,
are given below. The proof does not invoke a conditional local limit
theorem or a renewal theorem. Along the way we establish uniform
conditional upper mass bounds and smoothed testing inequalities that are
also useful for quantitative questions, but no quantitative
high-frequency hypothesis is needed for the main theorem.

\subsection{Organization}
Section~\ref{sec:setting} gives the precise setup and main theorem.
Section~\ref{sec:prelim} develops geometry and Gibbs conditioning;
Section~\ref{sec:spectral} establishes the spectral and aperiodicity
statements. Section~\ref{sec:averaging} proves the Fourier-energy and
smoothing estimates. Section~\ref{sec:rajchman} completes the adaptive
stopping argument and specifies the order of limits.

\section{Setting and principal statements}\label{sec:setting}

\subsection{The IFS, the Gibbs measure, and aperiodicity}

An affine change of coordinates allows us to take \(I=[0,1]\).
Let \(\A=\{1,\ldots,k\}\), \(k\geq2\), and
\(\Phi=\{f_i:I\to I:i\in\A\}\). Throughout,
\begin{equation}\label{eq:standing}
 0<r_-\leq |f_i'(x)|\leq r_+<1,\qquad
 f_i'\in C^\varepsilon(I),\qquad 0<\varepsilon\leq1.
\end{equation}
Here \(C^{1+\varepsilon}\) means a continuously differentiable map with
\(\varepsilon\)-H\"older derivative; the endpoint \(\varepsilon=1\) can be
read as \(C^{1,1}\). Thus no second derivative is needed even at that endpoint.
Assume the attractor \(K\) is not a singleton. Put
\[
 D=-\log r_+>0,\qquad D'=-\log r_-.
\]
Let \(\Sigma=\A^{\N}\), with left shift \(\sigma\) and coding map \(\pi\).
For a finite word \(w=w_1\cdots w_n\), write
\[
 f_w=f_{w_1}\circ\cdots\circ f_{w_n},\qquad
 C_w=\{\omega:\omega_1\cdots\omega_n=w\},\qquad
 \varphi_n=\sum_{j=0}^{n-1}\varphi\circ\sigma^j.
\]
The empty word is allowed, with \(f_\varnothing=\mathrm{id}\).

Start with an arbitrary real symbolic H\"older potential \(\varphi_0\).
After Ruelle normalization, write the potential as \(\varphi\), so that
\begin{equation}\label{eq:normalization}
 \LL_\varphi h(\omega)=\sum_{i\in\A}e^{\varphi(i\omega)}h(i\omega),
 \qquad \LL_\varphi\one=\one,\qquad \LL_\varphi^*\nu=\nu.
\end{equation}
The measure \(\nu\) is the invariant equilibrium/Gibbs measure, not an arbitrary
non-invariant measure merely comparable to it.
We study
\[
 \mu=\pi_*\nu,\qquad
 \widehat\mu(\xi)=\int e^{2\pi i\xi x}\dd\mu(x).
\]
Here is the normalization calculation. By the Ruelle--Perron--Frobenius theorem
\cite[Theorem 2.2]{PP}, choose \(h_0>0\) and a probability \(m_0\) such that
\[
 \LL_{\varphi_0}h_0=e^{P(\varphi_0)}h_0,
 \qquad \LL_{\varphi_0}^*m_0=e^{P(\varphi_0)}m_0,
 \qquad \int h_0\,dm_0=1.
\]
Set
\[
 \varphi=\varphi_0+\log h_0-\log h_0\circ\sigma-P(\varphi_0),
 \qquad d\nu=h_0\,dm_0.
\]
Then, for every continuous \(F\),
\[
 \LL_\varphi F
 =e^{-P(\varphi_0)}h_0^{-1}\LL_{\varphi_0}(h_0F),
 \qquad
 \int\LL_\varphi F\,d\nu
 =e^{-P(\varphi_0)}\int\LL_{\varphi_0}(h_0F)\,dm_0
 =\int F\,d\nu.
\]
Putting \(F=1\) in the operator identity gives \(\LL_\varphi1=1\).
Also \(\LL_\varphi(F\circ\sigma)=F\), so the invariance of \(\nu\) under
\(\LL_\varphi^*\) implies its shift invariance. The coboundary change of potential
does not change integrals against shift-invariant probabilities and subtracts
only the constant pressure; hence its invariant equilibrium measure is unchanged.
Because there are at least two branches and every branch weight is positive,
\(e^{\varphi(i\omega)}<1\) for all \(i,\omega\). Compactness gives
\(\sup\varphi<0\). Positivity of \(h_0\), compactness, and its H\"older regularity
also show that the normalized potential is symbolic H\"older.

Define the derivative roof and its sums by
\begin{equation}\label{eq:roof}
 \psi(\omega)=-\log|f_{\omega_1}'(\pi(\sigma\omega))|,\qquad
 S_n=\sum_{j=0}^{n-1}\psi\circ\sigma^j,\qquad
 \chi=\int\psi\dd\nu\in[D,D'].
\end{equation}
The chain rule gives the exact identity
\begin{equation}\label{eq:chain}
 S_n(v\omega)=-\log|f_v'(\pi\omega)|,\qquad |v|=n.
\end{equation}
For \(t\in\R\), set
\begin{equation}\label{eq:twist}
 Q_t=\LL_{\varphi+it\psi},\qquad
 Q_t^n h(\omega)=
 \sum_{|v|=n}e^{\varphi_n(v\omega)+itS_n(v\omega)}h(v\omega).
\end{equation}

\begin{hypothesis}[Derivative-cocycle aperiodicity]\label{hyp:AP}
For no \(t\ne0\) do there exist a symbolic H\"older function
\(u:\Sigma\to S^1\) and \(\lambda\in S^1\) such that
\begin{equation}\tag{AP}\label{eq:AP}
 e^{it\psi(i\omega)}u(i\omega)=\lambda u(\omega)
 \quad\text{for every }i\in\A,\ \omega\in\Sigma .
\end{equation}
\end{hypothesis}

This is the condition \(\Lambda_c=\{0\}\) in \cite[(1), Theorem 1.1]{ARHW},
with \(c(i,\omega)=-\log|f_i'(\pi\omega)|\).
It must not be confused with the weaker terminology ``aperiodic self-similar
IFS'' used elsewhere in that paper. For a periodic point \(z\) of period \(n\),
an obstruction \eqref{eq:AP} forces
\[
 tS_n(z)-n\arg\lambda\in2\pi\Z.
\]
In particular the shift in the periodic-orbit condition depends on \(n\).
Proposition~\ref{prop:lattice-equivalence} proves the equivalent additive formulation:
\AP\ excludes cohomology, through a real symbolic H\"older transfer function,
to a function taking values in any coset of \(\tfrac{2\pi}{t}\Z\), for every
\(t\ne0\). A transfer function is defined on \(\Sigma\); it need not descend to \(K\).

\begin{theorem}[Aperiodicity implies the Rajchman property]\label{thm:rajchman}
Assume \eqref{eq:standing}, that \(K\) is not a singleton, and \AP.
Let \(\nu\) be the invariant equilibrium measure of any real symbolic H\"older
potential. Then
\[
 \lim_{|\xi|\to\infty}\widehat{\pi_*\nu}(\xi)=0.
\]
No quantitative high-frequency assumption is required. No rate of convergence is asserted by this
qualitative theorem.
\end{theorem}

\subsection{Shared geometric and analytic notation}
\begin{equation}\label{eq:wordscales}
 R(w)=\norm{f_w'}_\infty,\qquad
 \ell(w)=R(w)^\varepsilon,\qquad
 \tau_{a,b}(x)=\log|f_a'(x)|-\log|f_b'(x)|.
\end{equation}
Thus \(\ell(w)\), not \(r_+^{\varepsilon |w|}\), is our phase scale.

For every word \(w\), define the tail conditional probabilities
\begin{equation}\label{eq:conditional}
 \nu_w=(\sigma^{|w|})_*
       \frac{\nu|_{C_w}}{\nu(C_w)},\qquad \mu_w=\pi_*\nu_w.
\end{equation}
Lemma~\ref{lem:frostman} proves, from the standing assumptions alone, that
there are \(d\in(0,1]\) and \(C_F\) such that
\begin{equation}\label{eq:Frostman}
 \sup_w\sup_x\mu_w(B_r(x))\leq C_F r^d\qquad(r>0).
\end{equation}
For \(T>0\), put
\begin{equation}\label{eq:profile}
 \mathcal A_n(T)=\int_{-T}^{T}\norm{Q_t^n\one}_{L^1(\nu)}\dd t .
\end{equation}

\paragraph{Conventions for constants and frequencies.}
Unless a dependence is displayed, a constant \(C\) may depend on the fixed IFS,
the potential, and the chosen symbolic metric, but not on a word, an iteration
number, or a frequency. Its value may change between inequalities. Any auxiliary
parameters on which it is allowed to depend are fixed explicitly before its use.
The spatial Fourier frequency is \(\xi\). The variable \(t\) is dual to the
logarithmic contraction \(S_n\), and is the frequency in \(Q_t\).
Our convention for a function of the scale variable is
\[
 \mathcal F G(t)=\int_{\R}e^{-its}G(s)\,ds,
 \qquad G(s)=\frac1{2\pi}\int_{\R}e^{its}\mathcal F G(t)\,dt
\]
whenever Fourier inversion applies. This differs by a factor \(2\pi\) from
the convention for \(\widehat\mu(\xi)\); both conventions are used consistently.

\section{Geometry and exact Gibbs conditioning}\label{sec:prelim}

If a symbolic H\"older potential has variations bounded by \(C\theta_0^m\),
choose \(\theta\in[\max\{\theta_0,r_+^\varepsilon\},1)\). Then it is Lipschitz for
\[
 d_\theta(\omega,\eta)=\theta^{|\omega\wedge\eta|}
 \quad(\omega\ne\eta),\qquad d_\theta(\omega,\omega)=0.
\]
Here \(\omega\wedge\eta\) is the longest common prefix. Put
\[
 \B=\Lip(\Sigma,d_\theta),\qquad
 \|h\|_\B=\|h\|_\infty+\Lip_\theta(h).
\]
This choice is available for every real symbolic H\"older potential; it is not a
regularity-matching assumption.

For completeness, \(\psi\in\B\). Suppose \(\omega,\eta\) share \(m\geq1\) letters.
Their shifted tails share \(m-1\) letters, so
\[
 |\pi(\sigma\omega)-\pi(\sigma\eta)|\leq r_+^{m-1}.
\]
If \(H_\psi\) is a common \(\varepsilon\)-H\"older constant for
\(\log|f_i'|\), then
\[
 |\psi(\omega)-\psi(\eta)|
 \leq H_\psi r_+^{\varepsilon(m-1)}
 \leq H_\psi\theta^{-1}d_\theta(\omega,\eta).
\]
When there is no common first symbol, \(d_\theta=1\) and the bound
\(|\psi(\omega)-\psi(\eta)|\leq2D'\) suffices. The existence of \(H_\psi\)
follows from \(|f_i'|\geq r_->0\) and the Lipschitz bound for the logarithm
on \([r_-,r_+]\).

\begin{lemma}[Uniform relative distortion and linearization]\label{lem:distortion}
There exist \(B_\psi\geq1\), \(L\geq1\), and \(C_{\rm lin}\) such that, for
every word \(w\) and \(x,y\in I\),
\begin{align}
 \bigl|\log|f_w'(x)|-\log|f_w'(y)|\bigr|
    &\leq B_\psi |x-y|^\varepsilon,\label{eq:logdist}\\
 L^{-1}R(w)\leq |f_w'(x)|&\leq R(w),\label{eq:dist}\\
 |f_w(x)-f_w(y)-f_w'(y)(x-y)|
    &\leq C_{\rm lin}|f_w'(y)|\,|x-y|^{1+\varepsilon}.
       \label{eq:Taylor}
\end{align}
Furthermore
\begin{align}
 L^{-1}R(u)R(v)&\leq R(uv)\leq R(u)R(v),\label{eq:product}\\
 L^{-1}r_-R(w)&\leq R(wi)\leq r_+R(w).\label{eq:child}
\end{align}
\end{lemma}

\begin{proof}\leavevmode
\paragraph{Logarithmic distortion.}
Let \(H_f=\max_i[f_i']_{C^\varepsilon}\). For \(a,b\in[r_-,r_+]\),
\(|\log a-\log b|\leq r_-^{-1}|a-b|\), and
\(\big||f_i'(x)|-|f_i'(y)|\big|\leq|f_i'(x)-f_i'(y)|\).
Thus \(H_\psi=H_f/r_-\) is a common H\"older constant for \(\log|f_i'|\).
For \(w=w_1\cdots w_n\), the chain rule gives
\[
 \log|f_w'(x)|=\sum_{j=1}^n
 \log|f_{w_j}'(f_{w_{j+1}\cdots w_n}(x))|.
\]
The suffix \(f_{w_{j+1}\cdots w_n}\) is \(r_+^{n-j}\)-Lipschitz. Consequently
\[
\begin{split}
 |\log|f_w'(x)|-\log|f_w'(y)||
 &\leq H_\psi\sum_{j=1}^n
 |f_{w_{j+1}\cdots w_n}(x)-f_{w_{j+1}\cdots w_n}(y)|^\varepsilon\\
 &\leq H_\psi\sum_{j=1}^n r_+^{\varepsilon(n-j)}|x-y|^\varepsilon\\
 &\leq \frac{H_\psi}{1-r_+^\varepsilon}|x-y|^\varepsilon.
\end{split}
\]
Take \(B_\psi=\max\{1,H_\psi/(1-r_+^\varepsilon)\}\).
Since \(I=[0,1]\), the variation on \(I\) is at most \(B_\psi\).
Choose \(x_w\) where \(|f_w'|\) attains \(R(w)\). Exponentiating the lower bound
\(\log|f_w'(x)|\geq\log R(w)-B_\psi\) gives \eqref{eq:dist} with
\(L=e^{B_\psi}\).

\paragraph{Relative linearization.}
Each \(f_i'\), and hence each \(f_w'\), has constant sign on \(I\), because it
is continuous and never zero. For \(z,y\in I\), the preceding estimate implies
\[
\begin{split}
 |f_w'(z)-f_w'(y)|
 &=\big||f_w'(z)|-|f_w'(y)|\big|\\
 &\leq |f_w'(y)|\bigl(e^{B_\psi|z-y|^\varepsilon}-1\bigr)\\
 &\leq B_\psi e^{B_\psi}|f_w'(y)|\,|z-y|^\varepsilon.
\end{split}
\]
Here \(e^v-1\leq ve^{B_\psi}\) for \(0\leq v\leq B_\psi\).
Integrating the derivative difference between \(y\) and \(x\) gives
\[
\begin{split}
 |f_w(x)-f_w(y)-f_w'(y)(x-y)|
 &\leq B_\psi e^{B_\psi}|f_w'(y)|
       \int_0^{|x-y|}s^\varepsilon\,ds\\
 &=\frac{B_\psi e^{B_\psi}}{1+\varepsilon}
     |f_w'(y)|\,|x-y|^{1+\varepsilon}.
\end{split}
\]
Thus \(C_{\rm lin}=B_\psi e^{B_\psi}/(1+\varepsilon)\) is valid. In particular
no derivative of order two has been used.

\paragraph{Products and children.}
The identity \(f_{uv}'=(f_u'\circ f_v)f_v'\) gives the upper product estimate
\(R(uv)\leq R(u)R(v)\). At a point where \(|f_v'|=R(v)\), the same identity
and \(\inf|f_u'|\geq L^{-1}R(u)\) give
\(R(uv)\geq L^{-1}R(u)R(v)\).
For a single letter \(i\), \(r_-\leq R(i)\leq r_+\), so
\eqref{eq:child} follows. All constants are independent of the word lengths.
\end{proof}

This gives the relative linearization needed in the decomposition strategy of
\cite[Lemmas 2.3--2.4]{ARHW}. The estimates are proved here with a multiplicative
constant. Consequently the full exponent \(\varepsilon\), rather than a smaller
one, is retained in \eqref{eq:Taylor}.

Define the geometric ultrametric
\begin{equation}\label{eq:gmetric}
 \gmet(\omega,\eta)=\ell(\omega\wedge\eta)\quad(\omega\ne\eta),
 \qquad \gmet(\omega,\omega)=0.
\end{equation}
To check the ultrametric inequality, the common prefix of \(\omega,\eta\)
has length at least the smaller of the common-prefix lengths of
\(\omega,\zeta\) and \(\zeta,\eta\), and agrees with that shorter prefix.
Since \(\ell(wi)\leq r_+^\varepsilon\ell(w)<\ell(w)\), this implies
\[
 \gmet(\omega,\eta)\leq
 \max\{\gmet(\omega,\zeta),\gmet(\zeta,\eta)\}.
\]
The metric separates distinct sequences even when their geometric codings coincide.
Writing \(\lambda_{\rm g}=r_+^\varepsilon\), we have
\begin{equation}\label{eq:metrics}
 \gmet\leq d_\theta,\quad
 |\pi\omega-\pi\eta|^\varepsilon\leq\gmet(\omega,\eta),\quad
 \gmet(v\omega,v\eta)\leq\lambda_{\rm g}^{|v|}\gmet(\omega,\eta).
\end{equation}
For the first inequality, if \(m=|\omega\wedge\eta|\), then
\(R(\omega\wedge\eta)^\varepsilon\leq r_+^{\varepsilon m}\leq\theta^m\).
The middle inequality follows because both coded points lie in
\(f_{\omega\wedge\eta}(I)\), whose diameter is at most \(R(\omega\wedge\eta)\).
For the last inequality, the common prefix after prepending \(v\) is
\(v(\omega\wedge\eta)\); hence \eqref{eq:product} gives
\[
 \ell(v(\omega\wedge\eta))\leq R(v)^\varepsilon
     \ell(\omega\wedge\eta)
 \leq r_+^{\varepsilon |v|}\gmet(\omega,\eta).
\]

Let
\[
 B_\varphi=\frac{\theta\,\Lip_\theta(\varphi)}{1-\theta}.
\]
For \(|v|=n\), put \(p_v(\omega)=e^{\varphi_n(v\omega)}\). Then
\begin{equation}\label{eq:branch-regularity}
 \begin{split}
 \sum_{|v|=n}p_v(\omega)&=1,\\
 |\log p_v(\omega)-\log p_v(\eta)|&\leq B_\varphi d_\theta(\omega,\eta),\\
 |S_n(v\omega)-S_n(v\eta)|&\leq B_\psi\gmet(\omega,\eta).
 \end{split}
\end{equation}
The first line is \(\LL_\varphi^n\one=\one\). For the second, prefixing gives
\[
 \begin{split}
 |\varphi_n(v\omega)-\varphi_n(v\eta)|
 &\leq\Lip_\theta(\varphi)\sum_{j=0}^{n-1}
       \theta^{n-j}d_\theta(\omega,\eta)\\
 &\leq\frac{\theta\Lip_\theta(\varphi)}{1-\theta}
       d_\theta(\omega,\eta).
 \end{split}
\]
For the third, apply \eqref{eq:chain}, then \eqref{eq:logdist}, then
\(|\pi\omega-\pi\eta|^\varepsilon\leq\gmet(\omega,\eta)\).
Notice that none of these constants grows with \(n\).

\begin{lemma}[Exact conditional kernels and decoupling]\label{lem:kernels}
For every word \(w\),
\begin{equation}\label{eq:kernel}
 \frac{\dd\nu_w}{\dd\nu}(\omega)
 =k_w(\omega):=\frac{e^{\varphi_{|w|}(w\omega)}}{\nu(C_w)},
 \qquad e^{-B_\varphi}\leq k_w\leq e^{B_\varphi}.
\end{equation}
For any two words \(u,v\),
\begin{equation}\label{eq:decouple-ratio}
 e^{-B_\varphi\theta^{|v|}}
 \leq\frac{k_{uv}}{k_v}
 \leq e^{B_\varphi\theta^{|v|}},
 \qquad
 \norm{\mu_{uv}-\mu_v}_{\TV}\leq C\theta^{|v|}.
\end{equation}
Here the total variation norm is the supremum of the integral against
measurable complex functions of modulus at most one.
\end{lemma}

\begin{proof}
Fix a word \(w\) of length \(m\). For a bounded Borel function \(F\), applying
\(\LL_\varphi^m\) to \(1_{C_w}(F\circ\sigma^m)\) leaves only the branch \(w\):
\[
 \LL_\varphi^m\bigl(1_{C_w}(F\circ\sigma^m)\bigr)(\eta)
 =e^{\varphi_m(w\eta)}F(\eta).
\]
The invariant-measure identity, first for continuous functions and then for
bounded Borel functions by equality of the corresponding measures, yields
\[
 \int_{C_w}F(\sigma^m\omega)\,d\nu(\omega)
 =\int F(\eta)e^{\varphi_m(w\eta)}\,d\nu(\eta).
\]
At \(F=1\) this gives
\(\nu(C_w)=\int p_w\,d\nu>0\). Dividing the general equality by \(\nu(C_w)\)
proves the density formula. From \eqref{eq:branch-regularity}, for all
\(\omega,\eta\),
\[
 e^{-B_\varphi}p_w(\omega)\leq p_w(\eta)
 \leq e^{B_\varphi}p_w(\omega).
\]
Integrating in \(\eta\) proves \(e^{-B_\varphi}\leq k_w(\omega)\leq e^{B_\varphi}\).
In particular, for every Borel set \(A\subset\Sigma\),
\begin{equation}\label{eq:qb-allsets}
 e^{-B_\varphi}\nu(C_w)\nu(A)
 \leq\nu(C_w\cap\sigma^{-|w|}A)
 \leq e^{B_\varphi}\nu(C_w)\nu(A).
\end{equation}
This comparison is available for all Borel targets, not just cylinders.

For words \(u,v\), split the Birkhoff sum at \(|u|\):
\[
 p_{uv}(\omega)=p_u(v\omega)p_v(\omega),\qquad
 \frac{\nu(C_{uv})}{\nu(C_v)}
 =\int p_u(v\eta)\,d\nu_v(\eta).
\]
Therefore
\[
 \frac{k_{uv}(\omega)}{k_v(\omega)}
 =\frac{p_u(v\omega)}{\int p_u(v\eta)\,d\nu_v(\eta)}.
\]
Since \(d_\theta(v\omega,v\eta)=\theta^{|v|}d_\theta(\omega,\eta)\),
\[
 |\log p_u(v\omega)-\log p_u(v\eta)|
 \leq B_\varphi\theta^{|v|}.
\]
Integrating the resulting two-sided comparison against the probability
\(\nu_v\) proves the ratio bounds in \eqref{eq:decouple-ratio}.
For any bounded Borel \(F\) with \(|F|\leq1\), it follows that
\[
\begin{split}
 \left|\int F\,d\nu_{uv}-\int F\,d\nu_v\right|
 &\leq\int\left|\frac{k_{uv}}{k_v}-1\right|\,d\nu_v\\
 &\leq e^{B_\varphi\theta^{|v|}}-1
 \leq B_\varphi e^{B_\varphi}\theta^{|v|}.
\end{split}
\]
The same estimate holds after any Borel pushforward: apply the preceding
inequality to \(F\circ\pi\). This proves the asserted total variation bound
on the geometric measures, with no injectivity requirement on \(\pi\).
\end{proof}

\begin{lemma}[Exact decompositions]\label{lem:decomposition}
For any finite prefix-free family \(\mathcal W\) whose cylinders partition
\(\Sigma\),
\begin{equation}\label{eq:exactdecomp}
 \mu=\sum_{w\in\mathcal W}\nu(C_w)(f_w)_*\mu_w.
\end{equation}
For a fixed word \(u\) and an integer \(m\geq1\),
\begin{equation}\label{eq:familydecomp}
 \mu_u=\sum_{|v|=m}\nu_u(C_v)(f_v)_*\mu_{uv}.
\end{equation}
\end{lemma}
\begin{proof}
For a bounded Borel function \(F:I\to\C\), use the disjoint partition by
\(C_w\), the coding identity, and the definition of \(\nu_w\):
\[
\begin{split}
 \int F\,d\mu
 &=\sum_{w\in\mathcal W}\int_{C_w}F(\pi\omega)\,d\nu(\omega)\\
 &=\sum_{w\in\mathcal W}\int_{C_w}
     F\bigl(f_w(\pi(\sigma^{|w|}\omega))\bigr)\,d\nu(\omega)\\
 &=\sum_{w\in\mathcal W}\nu(C_w)
     \int F(f_w(\pi\eta))\,d\nu_w(\eta)\\
 &=\sum_{w\in\mathcal W}\nu(C_w)\int F\,d((f_w)_*\mu_w).
\end{split}
\]
This proves \eqref{eq:exactdecomp} as an equality of measures.
For the conditional formula, the probabilities of the next \(m\) letters are
\[
 \nu_u(C_v)=\frac{\nu(C_{uv})}{\nu(C_u)},\qquad
 \sum_{|v|=m}\nu_u(C_v)=1.
\]
Conditional on these next letters being \(v\), the remaining tail law is
\(\nu_{uv}\). To see this directly, for Borel \(A\subset\Sigma\),
\[
 \frac{\nu_u(C_v\cap\sigma^{-m}A)}{\nu_u(C_v)}
 =\frac{\nu(C_{uv}\cap\sigma^{-(|u|+m)}A)}{\nu(C_{uv})}
 =\nu_{uv}(A).
\]
The same computation with \(F\circ\pi\) gives \eqref{eq:familydecomp}.
No comparison constant is used in either identity.
\end{proof}

\begin{lemma}[Uniform Frostman bound without separation]\label{lem:frostman}
There are \(d\in(0,1]\) and \(C_F\) for which \eqref{eq:Frostman} holds.
\end{lemma}
\begin{proof}\leavevmode
\paragraph{A uniformly missed branch.}
Choose \(x_1,x_2\in K\) with \(\Delta=|x_1-x_2|>0\), and choose codings of
these two points. For a common sufficiently large length \(m_0\), the two
corresponding image intervals \(f_{u_1}(I),f_{u_2}(I)\) have diameters less
than \(\Delta/4\), because their diameters are at most \(r_+^{m_0}\).
They contain \(x_1,x_2\), respectively, and hence have distance greater than
\(\Delta/2\). Fix \(r_0\in(0,1)\) so that this distance is greater than \(4r_0\).
Set
\[
 p_*=e^{-B_\varphi}\min\{\nu(C_{u_1}),\nu(C_{u_2})\}>0,
 \qquad c_*=r_-^{m_0}\in(0,1).
\]
Lemma~\ref{lem:kernels} gives \(\nu_u(C_{u_i})\geq p_*\) for every conditioning
word \(u\). In particular \(p_*\leq1/2\), since the two cylinders are disjoint.

\paragraph{A recursion on the entire conditional family.}
Define \(\Psi(r)=\sup_{u,x}\mu_u(B_r(x))\). It is bounded by one and nondecreasing
in \(r\). Fix \(r<r_0\), \(u\), and \(x\). A ball of diameter \(2r\) cannot meet
both selected image intervals. For every word \(v\) of length \(m_0\),
\(|f_v'|\geq c_*\), so \(f_v\) is monotone and its inverse is
\(c_*^{-1}\)-Lipschitz on its image. The preimage of \(B_r(x)\) is an interval
of diameter at most \(2r/c_*\), or is empty. It is therefore contained in a
ball of radius \(r/c_*\), allowing a center anywhere in \(\R\).
Using the exact conditional decomposition, and omitting a selected branch
whose image is missed, gives
\[
\begin{split}
 \mu_u(B_r(x))
 &=\sum_{|v|=m_0}\nu_u(C_v)\mu_{uv}(f_v^{-1}B_r(x))\\
 &\leq (1-p_*)\Psi(r/c_*).
\end{split}
\]
Taking the supremum in \(u,x\),
\begin{equation}\label{eq:frostman-recursion}
 \Psi(r)\leq(1-p_*)\Psi(r/c_*)\qquad(0<r<r_0).
\end{equation}
It is essential that \(\Psi\) includes all conditional measures. Replacing
\(\mu_{uv}\) by a comparison with a single fixed measure at every iteration
would introduce an unnecessary constant at every step.

\paragraph{Iteration.}
Put \(q_*=1-p_*\in(0,1)\) and
\[
 d_0=\frac{\log(1/q_*)}{\log(1/c_*)}>0.
\]
For \(0<r<r_0\), let
\(m=\lfloor\log(r_0/r)/\log(1/c_*)\rfloor\).
For every \(0\leq j<m\), \(r/c_*^j<r_0\), so iterating
\eqref{eq:frostman-recursion} \(m\) times is legitimate. It yields
\[
 \Psi(r)\leq q_*^m\leq q_*^{-1}(r/r_0)^{d_0}.
\]
Take \(d=\min\{d_0,1\}\). For \(r<r_0\leq1\), \(r^{d_0}\leq r^d\).
For \(r\geq r_0\), use \(\Psi(r)\leq1\leq r_0^{-d}r^d\).
Choosing \(C_F\) to dominate both constants proves the claim for every \(r>0\).
Letting \(r\downarrow0\) shows that each conditional measure is non-atomic.
\end{proof}

\begin{lemma}[Geometric stopping words]\label{lem:stopping}
For \(u>0\), let
\[
 \mathcal W(u)=\{v:R(v)\leq e^{-u}<R(v^-)\},
\]
where \(v^-\) deletes the last letter. This is a finite prefix-free cover,
and its words satisfy
\begin{equation}\label{eq:stoppingscales}
 \frac{r_-}{L^2}e^{-u}\leq |f_v'(x)|\leq e^{-u},\qquad
 \frac{u}{D'}\leq |v|\leq\frac{u}{D}+1.
\end{equation}
Consequently \(\rho_v:=(f_v)_*\mu_v\) obeys
\begin{equation}\label{eq:innergeometry}
 \diam\supp\rho_v\leq e^{-u},\qquad
 \rho_v(B_r(x))\leq C e^{du}r^d.
\end{equation}
\end{lemma}
\begin{proof}
Along every sequence, \(R(\omega|m)\leq r_+^m\to0\), and
\(R(\omega|(m+1))\leq r_+R(\omega|m)<R(\omega|m)\).
Starting with \(R(\varnothing)=1>e^{-u}\), there is a unique first crossing.
Two first-crossing words cannot be proper prefixes of one another; hence the
family is prefix-free and its cylinders partition \(\Sigma\).

Let \(m=|v|\) for a crossing word. Since \(r_-^m\leq R(v)\leq e^{-u}\),
we get \(m\geq u/D'\). For its preceding prefix,
\(e^{-u}<R(v^-)\leq r_+^{m-1}=e^{-D(m-1)}\), giving \(m<u/D+1\).
Only finitely many words have lengths in this interval, proving finiteness.
At the crossing, \eqref{eq:child} gives
\[
 R(v)\geq L^{-1}r_-R(v^-)>L^{-1}r_-e^{-u}.
\]
One more use of \eqref{eq:dist} yields
\[
 (r_-/L^2)e^{-u}<\inf_I|f_v'|\leq\sup_I|f_v'|=R(v)\leq e^{-u}.
\]
Since \(I\) has length one, \(\diam f_v(I)\leq e^{-u}\).
For a ball \(B_r(x)\), its inverse image under \(f_v\) is empty or is
contained in a ball of radius \(L^2r_-^{-1}e^u r\).
Lemma~\ref{lem:frostman} therefore gives
\[
 \rho_v(B_r(x))=\mu_v(f_v^{-1}B_r(x))
 \leq C_F(L^2/r_-)^d e^{du}r^d.
\]
This proves both conclusions, including uniformity over the stopping family.
\end{proof}

\begin{lemma}[Twisted duality]\label{lem:duality}
For bounded measurable \(H:\Sigma\to\C\),
\begin{equation}\label{eq:duality}
 \E\bigl[e^{itS_n}H\circ\sigma^n\bigr]
 =\int H(\omega)Q_t^n\one(\omega)\dd\nu(\omega).
\end{equation}
Moreover
\begin{equation}\label{eq:markovbounds}
 |Q_t^n h|\leq\LL_\varphi^n|h|,\qquad
 \norm{Q_t^n}_{L^2(\nu)\to L^2(\nu)}\leq1,\qquad
 |Q_t^n\one|\leq1.
\end{equation}
\end{lemma}
\begin{proof}
For each tail \(\eta\), the definition of the transfer operator gives
\[
\begin{split}
 \LL_\varphi^n\bigl(e^{itS_n}(H\circ\sigma^n)\bigr)(\eta)
 &=\sum_{|v|=n}p_v(\eta)e^{itS_n(v\eta)}H(\sigma^n(v\eta))\\
 &=H(\eta)\sum_{|v|=n}p_v(\eta)e^{itS_n(v\eta)}
 =H(\eta)Q_t^n1(\eta).
\end{split}
\]
Integration against \(\nu\) and \((\LL_\varphi^n)^*\nu=\nu\) prove
\eqref{eq:duality}. The positive coefficients \(p_v(\eta)\) sum to one.
Therefore, for any bounded measurable \(h\),
\[
 |Q_t^nh(\eta)|\leq\sum_{|v|=n}p_v(\eta)|h(v\eta)|,
 \qquad
 |Q_t^nh(\eta)|^2\leq\sum_{|v|=n}p_v(\eta)|h(v\eta)|^2.
\]
The second inequality is Cauchy--Schwarz with the weights \(p_v\).
Its integral is at most \(\int|h|^2\,d\nu\), giving the \(L^2\) contraction.
The operator consequently extends by density to \(L^2(\nu)\); the inequality
also shows that it is well-defined on almost-everywhere equivalence classes.
Taking \(h=1\) gives \(|Q_t^n1|\leq1\). The first inequality also gives
\(\|Q_t^nh\|_\infty\leq\|h\|_\infty\).

We will also use the untwisted adjoint identity
\begin{equation}\label{eq:untwisted-adjoint}
 \int F\,(G\circ\sigma^n)\,d\nu
 =\int (\LL_\varphi^nF)G\,d\nu.
\end{equation}
It follows by exactly the same branch calculation with \(t=0\) and a general
input \(F\), and extends to the integrable cases used below by approximation.
\end{proof}

\begin{corollary}[Geometry at the exact scale of an arbitrary word]
\label{cor:scaled-family}
For every word \(v\), put \(s_v=-\log R(v)\) and \(\rho_v=(f_v)_*\mu_v\).
With \(C\) independent of \(v\),
\begin{equation}\label{eq:exact-scaled-family}
 \diam\supp\rho_v\leq e^{-s_v},\qquad
 \rho_v(B_r(x))\leq C e^{ds_v}r^d\quad(r>0).
\end{equation}
Moreover, for a one-letter extension and every \(u>0\),
\begin{align}
 D\leq s_{vi}-s_v&\leq D'+\log L=:C_{\rm os},\label{eq:scale-increments}\\
 v\in\mathcal W(u)&\Longrightarrow u\leq s_v<u+C_{\rm os}.
 \label{eq:scale-overshoot}
\end{align}
\end{corollary}
\begin{proof}
The support diameter is at most \(R(v)\). By \eqref{eq:dist}, the inverse
of \(f_v\) is \(Le^{s_v}\)-Lipschitz. Thus the preimage of a ball of radius
\(r\) is contained in a ball of radius \(Le^{s_v}r\), and
Lemma~\ref{lem:frostman} gives \eqref{eq:exact-scaled-family} with
\(C=C_FL^d\). Taking negative logarithms in \eqref{eq:child} proves
\eqref{eq:scale-increments}. At a first crossing,
\(s_{v^-}<u\leq s_v\), and the upper increment bound gives
\eqref{eq:scale-overshoot}.
\end{proof}

\section{Untwisted theory, aperiodicity, and large deviations}\label{sec:spectral}

We use the following standard foundational result in exactly its symbolic
form, as in \cite[Theorem 2.2]{PP}. The full shift is topologically mixing
independently of the derivative-cocycle hypothesis \AP; the latter is not
needed for the untwisted Ruelle theorem.
For a real Lipschitz potential on a mixing finite shift, the Ruelle operator
has a simple positive leading eigenvalue and a strictly positive Lipschitz
eigenfunction; the remaining spectrum lies in a smaller disk. After
normalization, the leading eigenfunction is \(\one\), the dual fixed
probability is the full-support Gibbs measure \(\nu\), and
\begin{equation}\label{eq:RPF}
 \norm{\LL_\varphi^n h-\nu(h)\one}_{\B}
 \leq C\vartheta^n\norm{h}_{\B}
 \quad\text{for some }\vartheta<1.
\end{equation}

\begin{lemma}[Doeblin--Fortet estimate]\label{lem:LY}
There is \(C\), independent of \(t,n\), such that
\begin{equation}\label{eq:LY}
 \Lip_\theta(Q_t^n h)
 \leq\theta^n\Lip_\theta(h)+C(1+|t|)\norm{h}_\infty.
\end{equation}
In particular \(Q_t\) has essential spectral radius at most \(\theta\)
and spectral radius at most one. Any spectral point of modulus greater
than \(\theta\) is an isolated eigenvalue of finite multiplicity.
\end{lemma}
\begin{proof}
Write \(A_v(\omega)=p_v(\omega)e^{itS_n(v\omega)}\), for \(|v|=n\), and put
\(d=d_\theta(\omega,\eta)\). Splitting the difference with the weights at
\(\eta\) gives
\[
\begin{split}
 Q_t^nh(\omega)-Q_t^nh(\eta)
 ={}&\sum_{|v|=n}A_v(\eta)[h(v\omega)-h(v\eta)]\\
 &+\sum_{|v|=n}[A_v(\omega)-A_v(\eta)]h(v\omega).
\end{split}
\]
The first sum has modulus at most
\(\theta^n\Lip_\theta(h)d\sum_vp_v(\eta)=\theta^n\Lip_\theta(h)d\).
For the second, \eqref{eq:branch-regularity} gives
\[
\begin{split}
 |A_v(\omega)-A_v(\eta)|
 &\leq |p_v(\omega)-p_v(\eta)|
       +p_v(\eta)|e^{itS_n(v\omega)}-e^{itS_n(v\eta)}|\\
 &\leq p_v(\eta)
       \left(e^{B_\varphi d}-1+|t|B_\psi\gmet(\omega,\eta)\right)\\
 &\leq p_v(\eta)(B_\varphi e^{B_\varphi}+|t|B_\psi)d.
\end{split}
\]
Here \(d\leq1\), \(\gmet\leq d_\theta\), and
\(|e^{ix}-e^{iy}|\leq|x-y|\). Sum the last inequality and divide by \(d\)
to prove \eqref{eq:LY}.

We include the compact approximation that yields the essential-radius claim.
For each length-\(m\) cylinder choose a representative \(\omega_w\), and set
\[
 (E_mh)(\omega)=h(\omega_w)\quad\text{if }\omega\in C_w,
 \qquad |w|=m.
\]
This is a finite-rank operator on \(\B\). If two points are in different
length-\(m\) cylinders, their representatives have exactly the same common
prefix length as those points. If they are in the same cylinder, their
\(E_mh\) values are equal. Therefore
\[
 \Lip_\theta(E_mh)\leq\Lip_\theta(h),\quad
 \|h-E_mh\|_\infty\leq\theta^m\Lip_\theta(h),\quad
 \Lip_\theta(h-E_mh)\leq2\Lip_\theta(h).
\]
Apply \eqref{eq:LY} and the sup-norm contraction to \(h-E_mh\):
\[
 \|Q_t^n(I-E_m)\|_{\B\to\B}
 \leq2\theta^n+[1+C(1+|t|)]\theta^m.
\]
Since \(Q_t^nE_m\) is finite-rank, letting \(m\to\infty\) gives
\(\|Q_t^n\|_{\rm ess}\leq2\theta^n\), where the essential norm is distance
from the compact operators. The essential-spectral-radius formula
\[
 r_{\rm ess}(Q_t)=\lim_{n\to\infty}\|Q_t^n\|_{\rm ess}^{1/n}
\]
then gives \(r_{\rm ess}(Q_t)\leq\theta\); see
\cite[Chapter 10, Proposition 10.1]{PP} for that essential-radius formula.
This is the compact-approximation
version of the Doeblin--Fortet/quasi-compactness principle used in
\cite[Theorem II.5 and Chapter XIV]{HH}.

For fixed \(t\), the already proved estimates imply
\[
 \|Q_t^nh\|_\B\leq\theta^n\Lip_\theta(h)
       +[1+C(1+|t|)]\|h\|_\infty.
\]
Thus the powers are bounded on \(\B\) for that fixed \(t\); the spectral-radius
formula gives \(r(Q_t)\leq1\). The standard spectral decomposition outside the
essential spectrum now implies that any spectral point of modulus greater
than \(\theta\) is an isolated finite-multiplicity eigenvalue. In particular,
if \(r(Q_t)=1\), there is an eigenvalue on the unit circle.
\end{proof}

\begin{proposition}[The compact-frequency gap]\label{prop:compactgap}
Under \AP, \(r(Q_t|\B)<1\) for every \(t\ne0\).
For each \(0<a<A<\infty\), there are \(C\) and \(\vartheta_{a,A}<1\) such that
\[
 \sup_{a\leq|t|\leq A}\norm{Q_t^n}_{\B\to\B}
 \leq C\vartheta_{a,A}^n.
\]
\end{proposition}
\begin{proof}\leavevmode
\paragraph{Excluding peripheral eigenvalues.}
Suppose \(r(Q_t)=1\) for some \(t\ne0\). Lemma~\ref{lem:LY} supplies
\(h\in\B\setminus\{0\}\) and \(|\lambda|=1\) with \(Q_th=\lambda h\).
The triangle inequality gives \(|h|\leq\LL_\varphi|h|\). The continuous
nonnegative function \(\LL_\varphi|h|-|h|\) has integral zero. The measure
\(\nu\) has full support (each cylinder has positive measure by
Lemma~\ref{lem:kernels}); consequently that function vanishes at every point.
Thus \(\LL_\varphi|h|=|h|\). Since \(|h|\in\B\), the untwisted spectral gap
\eqref{eq:RPF}, applied to \(|h|\), implies
\[
 |h|=\lim_{n\to\infty}\LL_\varphi^n|h|=\nu(|h|)1=:c1,
 \qquad c>0.
\]
At every tail \(\omega\), the complex numbers
\(e^{it\psi(i\omega)}h(i\omega)\) all have modulus \(c\), and their positive
weighted average is \(\lambda h(\omega)\), also of modulus \(c\).
Equality in the triangle inequality forces all these numbers to coincide
with their average. Equivalently,
\[
 e^{it\psi(i\omega)}h(i\omega)=\lambda h(\omega)
 \quad\text{for every }i,\omega.
\]
Then \(u=h/c\) is a H\"older circle-valued solution of the forbidden equation.
This contradicts \AP. This argument is the complex Ruelle peripheral-spectrum
criterion of \cite[Theorem 4.5]{PP}, written with the present normalization;
compare also \cite[Chapter V]{HH}.

\paragraph{Uniformity on a fixed annulus.}
Multiplication is continuous on the Banach algebra \(\B\), and
\(Q_t=\LL_\varphi\circ M_{e^{it\psi}}\); hence \(t\mapsto Q_t\) is continuous
in operator norm. Let \(J=\{t:a\leq|t|\leq A\}\). For each \(t\in J\),
\(r(Q_t)<1\), so the spectral-radius formula gives an integer \(m_t\) for which
\(\|Q_t^{m_t}\|<1\). Choose \(\gamma_t\in(\|Q_t^{m_t}\|,1)\).
Continuity provides a neighborhood \(U_t\) on which
\(\|Q_s^{m_t}\|\leq\gamma_t\). Take a finite subcover
\(U_{t_1},\ldots,U_{t_j}\) of \(J\), with integers \(m_i\) and bounds \(\gamma_i\).
For \(s\in J\cap U_{t_i}\), write \(n=q m_i+r\), \(0\leq r<m_i\). Then
\[
 \|Q_s^n\|\leq\gamma_i^q\|Q_s^r\|
 \leq\gamma_i^{-1}K_i\bigl(\gamma_i^{1/m_i}\bigr)^n,
 \qquad K_i=\max_{0\leq r<m_i}\sup_{s\in J}\|Q_s^r\|<\infty.
\]
The finitely many constants \(\gamma_i^{-1}K_i\) have a finite maximum, and
\(\max_i\gamma_i^{1/m_i}<1\). These give the required uniform constants.
They are attached to the fixed annulus; nothing here controls their dependence
on its upper endpoint \(A\).
\end{proof}

\begin{proposition}[Perturbation at zero and positive variance]\label{prop:small}
For complex \(z\) near zero,
\[
 \LL_{\varphi+z\psi}^n
 =\lambda(z)^n\Pi(z)+N(z)^n,
 \qquad
 \Pi(z)N(z)=N(z)\Pi(z)=0,
\]
where \(\Pi(z)\) is an analytic rank-one projection,
\(\lambda(0)=1\), and \(\norm{N(z)^n}\leq C\vartheta_0^n\) uniformly,
for some \(\vartheta_0<1\).
Furthermore
\begin{equation}\label{eq:pressureexpansion}
 \log\lambda(z)=\chi z+\frac{\sigma_\psi^2}{2}z^2+O(|z|^3),
\end{equation}
Under \AP, one has \(\sigma_\psi^2>0\); consequently there are \(t_1,c_0>0\) such that
\[
 \norm{Q_t^n\one}_\infty
 \leq C e^{-c_0nt^2}+C\vartheta_0^n\qquad(|t|\leq t_1).
\]
\end{proposition}
\begin{proof}\leavevmode
\paragraph{Analytic spectral decomposition.}
The space \(\B\), with its displayed norm, is a unital Banach algebra:
\[
 \|fg\|_\infty\leq\|f\|_\infty\|g\|_\infty,\quad
 \Lip_\theta(fg)\leq\|f\|_\infty\Lip_\theta(g)
                       +\|g\|_\infty\Lip_\theta(f).
\]
Thus the exponential power series converges in \(\B\), locally uniformly in
\(z\in\C\). The family
\(L_z:=\LL_{\varphi+z\psi}=\LL_\varphi\circ M_{e^{z\psi}}\) is entire in operator
norm. By \eqref{eq:RPF}, the eigenvalue 1 of \(L_0\) is simple and isolated.
Choose a positively oriented circle \(\Gamma\) around 1 containing no other
point of its spectrum. Uniformly for \(w\in\Gamma\), the Neumann identity
\[
 (w-L_z)^{-1}=(w-L_0)^{-1}
 \sum_{j=0}^{\infty}\bigl[(L_z-L_0)(w-L_0)^{-1}\bigr]^j
\]
holds when \(|z|\) is sufficiently small. It proves analyticity of
\[
 \Pi(z)=\frac1{2\pi i}\int_\Gamma(w-L_z)^{-1}\,dw.
\]
The resolvent identity gives \(\Pi(z)^2=\Pi(z)\) and \(L_z\Pi(z)=\Pi(z)L_z\).
For a sufficiently small disk, \(\|\Pi(z)-\Pi(0)\|<1\), so its rank remains one.
Set
\[
 e(z)=\frac{\Pi(z)1}{\nu(\Pi(z)1)},\qquad \nu(e(z))=1.
\]
The denominator is nonzero near zero, since it equals one at zero.
The one-dimensional invariant range implies
\(L_ze(z)=\lambda(z)e(z)\), with analytic \(\lambda(z)\) and \(\lambda(0)=1\).
Put \(N(z)=L_z(I-\Pi(z))\). Then
\(N(z)\Pi(z)=\Pi(z)N(z)=0\), so
\(L_z^n=\lambda(z)^n\Pi(z)+N(z)^n\).

Choose \(r<\vartheta_0<1\) so that the spectrum of \(N(0)\) is contained in
\(\{|w|<r\}\). After reducing the \(z\)-disk, the resolvent of \(N(z)\) is
uniformly bounded on \(\{|w|=\vartheta_0\}\), and its spectrum remains inside
that circle. One justification of the latter assertion is to cover the compact
part of \(\{|w|\geq\vartheta_0\}\) up to a uniform operator-norm bound by
resolvent neighborhoods, and use the Neumann series outside that bound.
The holomorphic functional calculus gives
\[
 N(z)^n=\frac1{2\pi i}\int_{|w|=\vartheta_0}
         w^n(w-N(z))^{-1}\,dw,
 \qquad \|N(z)^n\|\leq C\vartheta_0^n.
\]
This gives the analytic perturbation construction corresponding to
\cite[Theorem III.8]{HH} and \cite[Chapter 4]{PP}, including the needed uniformity.

\paragraph{First derivative.}
Differentiate \(L_ze(z)=\lambda(z)e(z)\) at zero. Since \(e(0)=1\),
\(\nu(e'(0))=0\), and \(L_0^*\nu=\nu\), applying \(\nu\) to the derivative gives
\[
 \lambda'(0)=\nu(L_0'(1))
 =\nu(\LL_\varphi\psi)=\nu(\psi)=\chi.
\]

\paragraph{The variance and its coboundary characterization.}
Let \(g=\psi-\chi\), so \(\nu(g)=0\). The series
\[
 u=\sum_{j=1}^{\infty}\LL_\varphi^jg
\]
converges in \(\B\) by \eqref{eq:RPF}. Define \(m=g+u-u\circ\sigma\).
Because \(u=\LL_\varphi g+\LL_\varphi u\) and
\(\LL_\varphi(u\circ\sigma)=u\), we have \(\LL_\varphi m=0\).
For \(j>i\), shift invariance and \eqref{eq:untwisted-adjoint} imply
\[
 \int(m\circ\sigma^i)(m\circ\sigma^j)\,d\nu
 =\int m(m\circ\sigma^{j-i})\,d\nu
 =\int(\LL_\varphi^{j-i}m)m\,d\nu=0.
\]
Writing \(M_n=\sum_{j=0}^{n-1}m\circ\sigma^j\), orthogonality gives
\(\|M_n\|_2^2=n\|m\|_2^2\). Telescoping yields
\[
 S_n-n\chi=M_n+u\circ\sigma^n-u.
\]
The last summand has \(L^2\) norm at most \(2\|u\|_2\). Thus
\[
 \left|\|S_n-n\chi\|_2^2-n\|m\|_2^2\right|
 \leq4\sqrt n\,\|m\|_2\|u\|_2+4\|u\|_2^2.
\]
Consequently \(n^{-1}\operatorname{Var}_\nu(S_n)\to\int m^2\,d\nu\).

To identify this limit with the pressure derivative without suppressing a
differentiation step, set \(\widetilde L_z=\LL_{\varphi+zg}=e^{-\chi z}L_z\).
Its leading eigenvalue is \(\widetilde\lambda(z)=e^{-\chi z}\lambda(z)\), and
\(\widetilde\lambda'(0)=0\). Its spectral decomposition gives
\[
 F_n(z):=\mathbb E_\nu e^{z(S_n-n\chi)}
 =\widetilde\lambda(z)^n a(z)+b_n(z),
 \quad a(z)=\nu(\Pi(z)1),\quad a(0)=1.
\]
Choose a radius \(r_0>0\) within the perturbation disk so small that
\(e^{\chi r_0}\vartheta_0<\vartheta_1<1\) for some fixed \(\vartheta_1\).
Then \(b_n(z)=e^{-n\chi z}\nu(N(z)^n1)\) satisfies
\(|b_n(z)|\leq C\vartheta_1^n\) on \(|z|\leq r_0\).
Cauchy's estimate on \(|z|=r_0/2\) gives
\(|b_n''(0)|\leq 8C r_0^{-2}\vartheta_1^n\).
Twice differentiating at zero, and using \(\widetilde\lambda'(0)=0\), gives
\[
 \operatorname{Var}_\nu(S_n)=F_n''(0)
 =n\widetilde\lambda''(0)+a''(0)+b_n''(0).
\]
It follows that
\[
 (\log\lambda)''(0)=\widetilde\lambda''(0)=\int m^2\,d\nu
 =:\sigma_\psi^2\geq0.
\]
If this number is zero, continuity and full support imply \(m=0\) everywhere,
and hence \(\psi=\chi+u\circ\sigma-u\). For every real \(t\), the function
\(e^{itu}\) then satisfies the forbidden equation with \(\lambda=e^{it\chi}\).
Under \AP, this is impossible, so \(\sigma_\psi^2>0\).

\paragraph{Gaussian bound on the imaginary axis.}
Choose the analytic logarithm of \(\lambda\) equal to zero at \(z=0\).
The computations above and Taylor's theorem give
\eqref{eq:pressureexpansion}. At \(z=it\),
\[
 \operatorname{Re}\log\lambda(it)
 =-\frac{\sigma_\psi^2}{2}t^2+O(|t|^3).
\]
Choose \(t_1\in(0,1)\) so that the absolute value of the cubic remainder is
at most \(\sigma_\psi^2t^2/4\). Then
\(|\lambda(it)|\leq e^{-\sigma_\psi^2t^2/4}\).
The spectral decomposition, the uniform boundedness of \(\Pi(it)\), and
\(\|N(it)^n\|\leq C\vartheta_0^n\) now prove the stated bound on \(Q_t^n1\).
\end{proof}

\begin{lemma}[Exponential large deviations]\label{lem:LD}
For every \(\zeta>0\) there are \(C\) and \(c_{\rm LD}(\zeta)>0\) such that
\begin{equation}\label{eq:LD}
 \nu\{|S_n-n\chi|>\zeta n\}
 \leq C e^{-c_{\rm LD}(\zeta)n}.
\end{equation}
This conclusion does not require \AP.
\end{lemma}
\begin{proof}
The real-parameter part of Proposition~\ref{prop:small} does not use \AP.
For \(|s|\) in a sufficiently small fixed interval, its leading eigenvalue
is positive by the real Ruelle theorem, and
\[
 \log\lambda(s)\leq\chi s+C_1s^2
\]
for some \(C_1\geq1\). Reduce the interval so that \(\lambda(s)>\vartheta_0\).
The uniform spectral decomposition and boundedness of its leading projection
then give
\[
 \mathbb E_\nu e^{sS_n}
 =\nu(\LL_{\varphi+s\psi}^n1)
 \leq C\lambda(s)^n+C\vartheta_0^n
 \leq C'e^{n(\chi s+C_1s^2)}.
\]
For a prescribed \(\zeta>0\), choose \(s>0\) in this interval with
\(s\leq\zeta/(2C_1)\). Markov's inequality yields
\[
\begin{split}
 \nu\{S_n-n\chi>\zeta n\}
 &\leq e^{-s(n\chi+\zeta n)}\mathbb E_\nu e^{sS_n}\\
 &\leq C'e^{-n(s\zeta-C_1s^2)}
 \leq C'e^{-s\zeta n/2}.
\end{split}
\]
Using \(-s\) gives, in the same way,
\[
 \nu\{S_n-n\chi<-\zeta n\}
 \leq e^{-s\zeta n}\mathbb E_\nu e^{-s(S_n-n\chi)}
 \leq C'e^{-s\zeta n/2}.
\]
Add the two inequalities and take \(c_{\rm LD}(\zeta)=s\zeta/2>0\).
Only the first derivative \(\chi\) and a quadratic upper remainder were used;
positivity of the asymptotic variance was not needed.
\end{proof}

\begin{remark}
Aperiodicity plus Proposition~\ref{prop:compactgap} controls every fixed
compact frequency range. It does not, by compactness alone, control
\(|t|\leq e^{bn}\). Quantitative control of such growing ranges is the
additional input required for a quantitative conclusion; it is not supplied by aperiodicity alone.
\end{remark}

\subsection{The lattice-coset formulation of aperiodicity}

\begin{lemma}[A H\"older logarithm on the symbolic space]\label{lem:holder-lift}
Every symbolic H\"older function \(u:\Sigma\to S^1\) has a real symbolic H\"older
lift \(v:\Sigma\to\R\) satisfying \(u=e^{iv}\). The lift may be chosen Lipschitz
for any fixed symbolic metric for which \(u\) is Lipschitz.
\end{lemma}
\begin{proof}
Fix \(\theta_0<1\) with \(u\in\Lip(d_{\theta_0})\), and let
\(C_u=\Lip_{\theta_0}(u)\). Choose \(m\geq1\) so that
\(C_u\theta_0^m<1/2\). For each length-\(m\) cylinder \(C_w\), choose a point
\(z_w\in C_w\) and a real number \(a_w\in[-\pi,\pi]\) satisfying
\(e^{ia_w}=u(z_w)\). For \(\omega\in C_w\),
\[
 \left|\frac{u(\omega)}{u(z_w)}-1\right|<\frac12.
\]
The disk \(\{z:|z-1|<1/2\}\) avoids zero and the negative real axis. The
principal logarithm is analytic there and its derivative \(1/z\) has modulus
at most 2. Thus its imaginary part, the principal argument, is 2-Lipschitz
on that disk (integrate the derivative along the segment between two points).
Define
\[
 v(\omega)=a_w+\operatorname{Arg}\left(\frac{u(\omega)}{u(z_w)}\right)
 \quad(\omega\in C_w).
\]
Then \(e^{iv(\omega)}=u(\omega)\). Within one cylinder,
\[
 |v(\omega)-v(\eta)|\leq2|u(\omega)-u(\eta)|
 \leq2C_u d_{\theta_0}(\omega,\eta).
\]
Also \(|v|\leq3\pi/2\). If \(\omega,\eta\) belong to different length-\(m\)
cylinders, then \(d_{\theta_0}(\omega,\eta)\geq\theta_0^{m-1}\), so
\[
 |v(\omega)-v(\eta)|\leq3\pi
 \leq3\pi\theta_0^{-(m-1)}d_{\theta_0}(\omega,\eta).
\]
Combining the two cases proves a global Lipschitz bound. The use of clopen
cylinders is important: a global principal argument on the circle itself
would have a branch-cut discontinuity.
\end{proof}

\begin{proposition}[Aperiodicity and lattice cosets]\label{prop:lattice-equivalence}
Fix \(t\ne0\). The following are equivalent:
\begin{enumerate}[label=\textup{(\roman*)},leftmargin=2.4em]
\item There are a symbolic H\"older \(u:\Sigma\to S^1\) and \(\lambda\in S^1\)
with \(e^{it\psi(\omega)}u(\omega)=\lambda u(\sigma\omega)\) for every \(\omega\).
\item There are \(a\in\R\), a real symbolic H\"older function \(h\), and an
integer-valued locally constant function \(k\) such that
\begin{equation}\label{eq:lattice-representation}
 \psi=a+\frac{2\pi}{t}k+h\circ\sigma-h.
\end{equation}
\end{enumerate}
Consequently \AP\ is equivalent to saying that, for no \(t\ne0\), \(\psi\) is
cohomologous through a real symbolic H\"older transfer function to a function
taking values in a coset of \((2\pi/t)\Z\).
\end{proposition}
\begin{proof}
Assume (ii), and define \(u=e^{ith}\), \(\lambda=e^{ita}\). Since \(k\) is
integer-valued,
\[
\begin{split}
 e^{it\psi(\omega)}u(\omega)
 &=e^{ita}e^{2\pi i k(\omega)}
   e^{it[h(\sigma\omega)-h(\omega)]}e^{ith(\omega)}\\
 &=\lambda e^{ith(\sigma\omega)}=\lambda u(\sigma\omega).
\end{split}
\]
The exponential of a bounded real H\"older function is H\"older, so (i) follows.

Conversely suppose (i). Choose \(a\in\R\) such that \(e^{ita}=\lambda\).
By Lemma~\ref{lem:holder-lift}, write \(u=e^{iv}=e^{ith}\) with \(h=v/t\) real
and symbolic H\"older. Substitution in (i) gives
\[
 e^{it[\psi+h-h\circ\sigma-a]}=1.
\]
Hence
\[
 k:=\frac{t}{2\pi}\bigl(\psi+h-h\circ\sigma-a\bigr)
\]
is integer-valued. It is symbolic H\"older: choose a common symbolic metric
for \(\psi,h\), and note that the shift is Lipschitz for that metric.
If \(k\) has Lipschitz constant \(C_k\), choose \(j\) so large that
\(C_k\theta^j<1\). On a length-\(j\) cylinder, any two values of \(k\) then
differ by less than one, so, being integers, they are equal. Thus \(k\) is
locally constant. Rearranging gives \eqref{eq:lattice-representation}.

A function \(r\) with values in \(a+(2\pi/t)\Z\) and
\(\psi=r+h\circ\sigma-h\) is automatically H\"older when \(\psi,h\) are;
therefore \(k=t(r-a)/(2\pi)\) is locally constant by the preceding argument.
This verifies the stated cohomological formulation without requiring any
extra regularity of the representative as a separate assumption.
\end{proof}

The translation of the lattice is indispensable: it corresponds to the
arbitrary constant phase \(\lambda\). Excluding only representatives with
values in \((2\pi/t)\Z\) would exclude only \(\lambda=1\), a weaker condition.
The cohomology is on \((\Sigma,\sigma)\); \(h\) is not required to be constant
on fibers of \(\pi\). For a periodic point \(z\) with \(\sigma^nz=z\), summing
\eqref{eq:lattice-representation} gives
\[
 t(S_n(z)-na)=2\pi\sum_{j=0}^{n-1}k(\sigma^jz)\in2\pi\Z.
\]
%We use this necessary periodic-orbit condition in examples; no converse
%Liv\v{s}ic theorem is needed in the arguments of this manuscript.

\subsection{The estimates needed for the qualitative theorem}

\begin{lemma}[A variance bound at every time]\label{lem:variance-linear}
Without assuming \AP, there is \(C_{\rm var}<\infty\) such that
\[
 \int(S_n-n\chi)^2\,d\nu\leq C_{\rm var}n\qquad(n\geq1).
\]
In particular, for \(A>0\),
\[
 \nu\{|S_n-n\chi|>A\sqrt n\}\leq C_{\rm var}/A^2.
\]
\end{lemma}
\begin{proof}
Put \(g=\psi-\chi\). By \eqref{eq:untwisted-adjoint} and \eqref{eq:RPF},
\[
 \left|\int g(g\circ\sigma^j)\,d\nu\right|
 =\left|\int(\LL_\varphi^jg)g\,d\nu\right|
 \leq C\vartheta^j\|g\|_\B\|g\|_{L^1(\nu)}
 \qquad(j\geq1).
\]
Expand the square and use shift invariance:
\[
\begin{split}
 \int\left(\sum_{j=0}^{n-1}g\circ\sigma^j\right)^2\,d\nu
 &=n\int g^2\,d\nu
   +2\sum_{j=1}^{n-1}(n-j)\int g(g\circ\sigma^j)\,d\nu\\
 &\leq n\left(\|g\|_2^2+
       2C\|g\|_\B\|g\|_1\sum_{j=1}^{\infty}\vartheta^j\right).
\end{split}
\]
The displayed finite constant is an admissible \(C_{\rm var}\).
Chebyshev's inequality gives the second conclusion. Unlike a central limit
theorem, this estimate does not require identifying a limiting distribution.
\end{proof}

\begin{corollary}[Fixed-bandwidth absolute transfer integral]\label{cor:fixedband}
Assume \AP. Define
\[
 J_n(T)=\int_{-T}^{T}\|Q_t^n1\|_\infty\,dt.
\]
There is a constant \(C_0\), independent of \(T\geq1\), such that for every
fixed \(T\geq1\) there are \(C_T<\infty\) and \(\vartheta_T<1\) with
\begin{equation}\label{eq:fixedband}
 J_n(T)\leq C_0n^{-1/2}+C_T\vartheta_T^n\qquad(n\geq1).
\end{equation}
The constants \(C_T,\vartheta_T\) are not asserted uniform in \(T\).
\end{corollary}
\begin{proof}
Choose \(t_1\in(0,1)\) from Proposition~\ref{prop:small}, once and for all.
On \([-t_1,t_1]\),
\[
 \int_{-t_1}^{t_1}\|Q_t^n1\|_\infty\,dt
 \leq C\int_{\R}e^{-c_0nt^2}\,dt+2Ct_1\vartheta_0^n
 =C\sqrt{\pi/c_0}\,n^{-1/2}+2Ct_1\vartheta_0^n.
\]
On \(t_1\leq|t|\leq T\), Proposition~\ref{prop:compactgap} gives a bound
\(2TC_T'\vartheta_{t_1,T}^n\). Take
\(\vartheta_T=\max\{\vartheta_0,\vartheta_{t_1,T}\}<1\) and enlarge \(C_T\).
The coefficient of \(n^{-1/2}\) is independent of \(T\), as required.
\end{proof}

\section{Logarithmic Fourier averages and a smoothed operator inequality}
\label{sec:averaging}

\begin{lemma}[Fourier energy from an upper mass bound]\label{lem:energy}
Let \(\rho\) be a probability measure on \(\R\) with
\(\rho(B_r(x))\leq C_\rho r^d\) for all \(r>0\), where \(d>0\).
Then, for every \(U>0\),
\begin{align}
 \int_{-U}^{U}|\widehat\rho(v)|^2\dd v
     &\leq C_d C_\rho U^{1-d},\label{eq:energy}\\
 \int_U^\infty|\widehat\rho(v)|^2\frac{\dd v}{v}
     &\leq C_d C_\rho U^{-d}.\label{eq:logenergy}
\end{align}
Consequently, for \(A<B\) and \(\xi\ne0\),
\begin{equation}\label{eq:logaverage}
 \int_A^B|\widehat\rho(\xi e^{-s})|^2\dd s
 \leq C_d C_\rho\left(\frac{e^B}{|\xi|}\right)^d.
\end{equation}
\end{lemma}
\begin{proof}
For every \(v\),
\[
 |\widehat\rho(v)|^2
 =\iint e^{2\pi i v(x-y)}\,d\rho(x)\,d\rho(y).
\]
The Gaussian identity
\[
 \int_\R e^{-(v/U)^2}e^{2\pi ivz}\,dv
 =\sqrt\pi\,Ue^{-\pi^2U^2z^2}
\]
and Fubini's theorem give
\[
\begin{split}
 \int_{-U}^{U}|\widehat\rho(v)|^2\,dv
 &\leq e\int_\R e^{-(v/U)^2}|\widehat\rho(v)|^2\,dv\\
 &=e\sqrt\pi\,U\iint e^{-\pi^2U^2(x-y)^2}\,d\rho(x)\,d\rho(y).
\end{split}
\]
%Fubini is legitimate because the absolute value of the integrand before
%integrating in \(v\) is bounded by the integrable Gaussian, and \(\rho\) is a probability measure.
Fix \(y\). On \(|x-y|\leq U^{-1}\), the mass bound gives
\(C_\rho U^{-d}\). On
\(2^{j-1}U^{-1}<|x-y|\leq2^jU^{-1}\), the integrand is at most
\(e^{-\pi^24^{j-1}}\), and the mass is at most \(C_\rho2^{jd}U^{-d}\).
Closed-ball bounds follow from the stated open-ball bounds by taking radii
decreasing to the desired radius. Therefore
\[
 \int e^{-\pi^2U^2(x-y)^2}\,d\rho(x)
 \leq C_\rho U^{-d}
       \left(1+\sum_{j=1}^{\infty}2^{jd}e^{-\pi^24^{j-1}}\right)
 \leq C_d C_\rho U^{-d}.
\]
Integrating in \(y\) proves \eqref{eq:energy}.

For the logarithmic integral, split into dyadic intervals. On the \(j\)-th,
\[
\begin{split}
 \int_{2^jU}^{2^{j+1}U}|\widehat\rho(v)|^2\,\frac{dv}{v}
 &\leq\frac1{2^jU}
       \int_{-2^{j+1}U}^{2^{j+1}U}|\widehat\rho(v)|^2\,dv\\
 &\leq C_dC_\rho\frac{(2^{j+1}U)^{1-d}}{2^jU}
 =C_dC_\rho2^{1-d}2^{-jd}U^{-d}.
\end{split}
\]
The series \(\sum_{j\geq0}2^{-jd}\) converges because \(d>0\).
This proves \eqref{eq:logenergy}.
Finally, put \(v=|\xi|e^{-s}\), so \(|ds|=dv/v\), to obtain
\[
 \int_A^B|\widehat\rho(\xi e^{-s})|^2\,ds
 =\int_{|\xi|e^{-B}}^{|\xi|e^{-A}}|\widehat\rho(v)|^2\,\frac{dv}{v}
 \leq C_dC_\rho(|\xi|e^{-B})^{-d}.
\]
For negative \(\xi\), the equality uses
\(\widehat\rho(-v)=\overline{\widehat\rho(v)}\).
At no stage was pointwise Fourier decay of \(\rho\) assumed.
\end{proof}

The dilation average in \eqref{eq:logaverage} plays the role of
\cite[Lemma 2.6 and Section 4]{ARHW}.
The stronger exponent \(d\), rather than a loss such as \(d/(1+d)\), is
available because the whole conditional family has a power upper mass
bound.

\begin{lemma}[Smoothed testing with an arbitrary tail partition]
\label{lem:smoothed}
Let \(\{A_j\}_{j\in J}\) be a finite measurable partition of \(\Sigma\).
For each \(j\), let \(G_j:\R\to[0,\infty)\) be compactly supported and
globally Lipschitz. Set
\[
 M=\max_j\norm{G_j}_{L^1(\R)},\qquad
 \Lambda=\max_j\Lip(G_j).
\]
For \(T\geq1\),
\begin{equation}\label{eq:smoothed}
 \E\left[\sum_jG_j(S_n)\one_{A_j}\circ\sigma^n\right]
 \leq C M\mathcal A_n(T)+C\frac{\Lambda}{T}.
\end{equation}
The constant is independent of \(J,n,T\) and the partition.
\end{lemma}
\begin{proof}
Choose a real even \(b_0\in C_c^\infty((-1,1))\) with \(b_0(0)=1\), and let
\[
 \zeta(s)=\frac1{2\pi}\int e^{its}b_0(t)\,dt.
\]
Repeated integration by parts shows that \(\zeta\) is Schwartz. It is real and
even, its Fourier transform is \(b_0\), and \(\int\zeta=1\).
We do not require \(\zeta\) to be nonnegative. Put
\(\zeta_T(s)=T\zeta(Ts)\), and \(G_{j,T}=G_j*\zeta_T\).
For every \(s\),
\[
\begin{split}
 |G_j(s)-G_{j,T}(s)|
 &=\left|\int\zeta(y)[G_j(s)-G_j(s-y/T)]\,dy\right|\\
 &\leq\frac{\Lambda}{T}\int|y|\,|\zeta(y)|\,dy.
\end{split}
\]
For each \(\omega\), exactly one of the indicators
\(1_{A_j}(\sigma^n\omega)\) equals one. Hence the difference between the original
summed random variable and its smoothed version is bounded in absolute value
by \(C\Lambda/T\), without a factor \(|J|\).

The Fourier transform satisfies
\[
 \mathcal F G_{j,T}(t)=\mathcal FG_j(t)b_0(t/T),\quad
 |\mathcal F G_{j,T}(t)|\leq\|b_0\|_\infty\|G_j\|_1\leq CM,
\]
and is zero outside \([-T,T]\). This transform is integrable, so Fourier
inversion applies. The finite sum and the integrals may be interchanged:
their absolute values are bounded by a constant times \(M\) over a finite
frequency interval and a probability space. Lemma~\ref{lem:duality} gives
\[
\begin{split}
 \mathbb E_\nu\sum_jG_{j,T}(S_n)1_{A_j}\circ\sigma^n
 =\frac1{2\pi}\int_{-T}^{T}
   \sum_j\mathcal F G_{j,T}(t)
      \left(\int_{A_j}Q_t^n1\,d\nu\right)dt.
\end{split}
\]
Taking absolute values and using the partition one more time,
\[
 \left|\sum_j\mathcal F G_{j,T}(t)
                  \int_{A_j}Q_t^n1\,d\nu\right|
 \leq CM\sum_j\int_{A_j}|Q_t^n1|\,d\nu
 =CM\|Q_t^n1\|_{L^1(\nu)}.
\]
Integration in \(t\), followed by the approximation estimate, proves the claim.
The original test functions are nonnegative, but their smoothed versions need
not be; the use of the absolute value of the smoothed expectation handles this.
\end{proof}

\begin{remark}\label{rem:partition}
The partition is summed \emph{before} applying a norm.
Thus there is no cylinder-counting loss, no norm of a target indicator,
and no supremum over the tail variable. This is the reason that an
\(L^1(\nu)\)-averaged transfer estimate suffices.
\end{remark}

\begin{lemma}[Smoothed testing with overlapping tail sets]\label{lem:overlap-testing}
Let \(A_1,\ldots,A_J\) be arbitrary Borel subsets of \(\Sigma\), not necessarily
disjoint. Let \(G_j:\R\to[0,\infty)\) be compactly supported Lipschitz functions.
Suppose
\[
 F(s,\omega)=\sum_{j=1}^{J}1_{A_j}(\omega)G_j(s)
\]
is globally Lipschitz as a function of \(s\), with Lipschitz constant at most
\(\Lambda_F\), uniformly in \(\omega\). Then, for \(T\geq1\),
\begin{equation}\label{eq:overlap-testing}
 \mathbb E_\nu F(S_n,\sigma^n\omega)
 \leq C\left(\sum_{j=1}^{J}\nu(A_j)\|G_j\|_1\right)J_n(T)
       +C\frac{\Lambda_F}{T},
 \qquad
 J_n(T)=\int_{-T}^{T}\|Q_t^n1\|_\infty\,dt.
\end{equation}
The constant depends only on the fixed mollifier.
\end{lemma}
\begin{proof}
Smooth the combined function, not its error terms separately:
\[
 F_T(s,\omega)=\int\zeta(y)F(s-y/T,\omega)\,dy.
\]
The assumed global Lipschitz bound gives
\(\sup_{s,\omega}|F-F_T|\leq C\Lambda_F/T\).
Since the sum is finite,
\(F_T(s,\omega)=\sum_j1_{A_j}(\omega)(G_j*\zeta_T)(s)\).
Fourier inversion and twisted duality give
\[
 \mathbb E_\nu F_T(S_n,\sigma^n\omega)
 =\frac1{2\pi}\int_{-T}^{T}b_0(t/T)
   \sum_j\mathcal FG_j(t)\left(\int_{A_j}Q_t^n1\,d\nu\right)dt.
\]
Here the finite sum is not a partition. Instead estimate each integral by
\(\nu(A_j)\|Q_t^n1\|_\infty\), and use
\(|\mathcal FG_j(t)|\leq\|G_j\|_1\).
This proves the first term in \eqref{eq:overlap-testing}; adding the uniform
approximation error proves the assertion.
The coefficient of that approximation error is \(\Lambda_F\), not
\(\sum_j\Lip(G_j)\). In Section~\ref{sec:rajchman}, bounded overlap of the
supports in the \(s\)-variable will give a \(\Lambda_F\) independent of the
number of candidate tail words.
\end{proof}

\section{Aperiodicity Implies Rajchman}\label{sec:rajchman}

This section proves Theorem~\ref{thm:rajchman}. Throughout this section we assume
only the standing \(C^{1+\varepsilon}\) contraction hypotheses, the nontriviality
of \(K\), the invariant H\"older Gibbs structure, and \AP. We do not assume
any high-frequency contraction hypothesis.

\subsection{Why the inner stopping scale must depend on the outer word}

Under \AP\ alone, the available input is
Corollary~\ref{cor:fixedband}: for every \emph{fixed} \(T\),
\[
 J_n(T)=\int_{-T}^{T}\|Q_t^n1\|_\infty\,dt
 \leq C_0n^{-1/2}+C_T\vartheta_T^n.
\]
If the scale test functions had Lipschitz constants growing exponentially with
\(n\), a fixed bandwidth would not approximate them. We instead arrange that
\emph{each retained outer word has the same fixed large effective frequency}
after the inner stopping block. The remaining dependence on the outer word
is converted into a bounded-width interval in the scale variable.
The resulting tail cylinders need not be a partition, which is why
Lemma~\ref{lem:overlap-testing} was proved separately.

Put
\[
 C_{\rm dist}=\log L,\qquad C_{\rm os}=D'+\log L,
 \qquad B_0=C_{\rm os}+C_{\rm dist}.
\]
These constants depend only on the IFS. For a word \(w\), use the notation
\(s_w=-\log R(w)\), including \(s_\varnothing=0\).
The chain rule and \eqref{eq:dist} imply
\begin{equation}\label{eq:Sn-vs-word}
 s_w\leq S_n(\omega)\leq s_w+C_{\rm dist}
 \qquad(\omega\in C_w,\ |w|=n).
\end{equation}

Fix \(A\geq1\) and \(M\geq1\), for now. They will be sent to large values
only after the spatial limit has been taken. For \(q=|\xi|\) sufficiently large,
let
\begin{equation}\label{eq:raj-n}
 \ell_\xi=\log q,\qquad
 n=\left\lfloor\frac{\ell_\xi}{2\chi}\right\rfloor\geq1,
 \qquad 2\chi n\leq\ell_\xi<2\chi(n+1).
\end{equation}
Define the retained outer words and the smallest inner scale by
\begin{equation}\label{eq:raj-good}
 \mathcal G_n(A)=\{w\in\A^n:|s_w-n\chi|\leq A\sqrt n\},
 \qquad U_n=\chi n-A\sqrt n-M.
\end{equation}
For a retained \(w\), set
\begin{equation}\label{eq:raj-adaptive-scale}
 u_w=\ell_\xi-M-s_w.
\end{equation}
We will assume \(n\) is large enough that \(U_n\geq\chi n/2>0\) and
\(A\sqrt n\geq2C_{\rm dist}\). For example it suffices to take \(n\) at least
\[
 n_0(A,M)=\left\lceil\max\left\{1,4C_{\rm dist}^2,
                      \frac{16A^2}{\chi^2},\frac{4M}{\chi}\right\}\right\rceil.
\]
Indeed the last two bounds imply \(A\sqrt n\leq\chi n/4\) and \(M\leq\chi n/4\).

\subsection{Adaptive cylinders and their multiplicity}

\begin{lemma}[Retained outer words and candidate inner words]\label{lem:raj-candidates}
With the preceding notation and \(n\geq n_0(A,M)\),
\begin{equation}\label{eq:raj-badmass}
 \sum_{w\notin\mathcal G_n(A)}\nu(C_w)\leq\frac{4C_{\rm var}}{A^2}.
\end{equation}
For each retained \(w\), choose the stopping family \(\mathcal W(u_w)\).
Let \(\mathcal V=\mathcal V(n,\xi,A,M)\) be the union of these families, with
repeated words included only once. Then \(\mathcal V\) is finite, and each
\(v\in\mathcal V\) satisfies \(|v|\geq U_n/D'\) and
\begin{equation}\label{eq:raj-scale-range}
 \ell_\xi-M-n\chi-A\sqrt n
 \leq s_v
 <\ell_\xi-M-n\chi+A\sqrt n+C_{\rm os}.
\end{equation}
In particular
\begin{equation}\label{eq:raj-count}
 \sum_{v\in\mathcal V}\nu(C_v)
 \leq 1+\frac{2A\sqrt n+C_{\rm os}}D
 \leq C(A\sqrt n+1),
\end{equation}
where the constant is independent of \(n,\xi,A,M\).
If \(w\in\mathcal G_n(A)\), \(v\in\mathcal W(u_w)\), and \(\omega\in C_{wv}\),
then, for
\(\beta_v=\ell_\xi-M-s_v\),
\begin{equation}\label{eq:raj-alignment}
 0\leq S_n(\omega)-\beta_v\leq B_0.
\end{equation}
\end{lemma}
\begin{proof}
If \(w\) is not retained, \eqref{eq:Sn-vs-word} implies, for every \(\omega\in C_w\),
\[
 |S_n(\omega)-n\chi|
 \geq|s_w-n\chi|-C_{\rm dist}
 >A\sqrt n-C_{\rm dist}\geq A\sqrt n/2.
\]
The union of the non-retained cylinders is therefore contained in this deviation
event. Lemma~\ref{lem:variance-linear}, with Chebyshev's inequality, gives
\eqref{eq:raj-badmass}.

For a retained word, \eqref{eq:raj-n} and its defining bounds imply
\[
 u_w=\ell_\xi-M-s_w
 \geq2\chi n-M-(n\chi+A\sqrt n)=U_n>0.
\]
Thus \(\mathcal W(u_w)\) is well-defined and finite, and
\(|v|\geq u_w/D'\geq U_n/D'\) by Lemma~\ref{lem:stopping}.
There are finitely many retained outer words, so \(\mathcal V\) is finite.
For a member of \(\mathcal W(u_w)\),
\(u_w\leq s_v<u_w+C_{\rm os}\) by \eqref{eq:scale-overshoot}.
Substituting \(|s_w-n\chi|\leq A\sqrt n\) proves \eqref{eq:raj-scale-range}.

Fix a tail \(\eta\). All words \(v\) with \(\eta\in C_v\) are prefixes of that
same tail. The values \(s_{\eta|j}\) increase by at least \(D\) at each additional
letter, by \eqref{eq:scale-increments}. In an interval of length
\(2A\sqrt n+C_{\rm os}\), there can be at most
\(1+(2A\sqrt n+C_{\rm os})/D\) values separated by at least \(D\).
Consequently the pointwise count \(\sum_{v\in\mathcal V}1_{C_v}(\eta)\) has this
upper bound. Integrate it against \(\nu\) to obtain \eqref{eq:raj-count}.
The family is not being treated as a partition.

Finally let \(v\in\mathcal W(u_w)\), and put \(e_v=s_v-u_w\in[0,C_{\rm os})\).
The definition of \(\beta_v\) gives \(\beta_v=s_w-e_v\).
By \eqref{eq:Sn-vs-word}, \(S_n(\omega)-s_w\in[0,C_{\rm dist}]\).
Thus
\[
 S_n(\omega)-\beta_v=[S_n(\omega)-s_w]+e_v
 \in[0,C_{\rm dist}+C_{\rm os}],
\]
which is \eqref{eq:raj-alignment}.
\end{proof}

\subsection{Test functions with uniformly bounded overlap in scale}

Use the fixed piecewise linear cutoff
\begin{equation}\label{eq:raj-cutoff}
 \chi_0(r)=
 \begin{cases}
 0,&r\leq-1,\\
 r+1,&-1<r<0,\\
 1,&0\leq r\leq B_0,\\
 B_0+1-r,&B_0<r<B_0+1,\\
 0,&r\geq B_0+1.
 \end{cases}
\end{equation}
It has Lipschitz constant one, values in \([0,1]\), and support contained in
\([-1,B_0+1]\). For each \(v\in\mathcal V\), put
\begin{equation}\label{eq:raj-test}
 \rho_v=(f_v)_*\mu_v,\qquad
 g_v(s)=|\widehat{\rho_v}(\xi e^{-s})|^2,\qquad
 G_v(s)=\chi_0(s-\beta_v)g_v(s).
\end{equation}
These objects depend on \(\xi,n,A,M\), but the estimates below do not depend
on the number of words in \(\mathcal V\).

\begin{lemma}[Uniform test-function estimates and combined smoothing]
\label{lem:raj-tests}
There is \(C\), depending only on the fixed system and potential, such that
\begin{equation}\label{eq:raj-test-norms}
 \sup_{v\in\mathcal V}\|G_v\|_1\leq Ce^{-dM},\qquad
 \sup_{v\in\mathcal V}\Lip(G_v)\leq Ce^M.
\end{equation}
The combined function
\begin{equation}\label{eq:raj-F}
 F(s,\eta)=\sum_{v\in\mathcal V}1_{C_v}(\eta)G_v(s)
\end{equation}
is nonnegative, bounded by a fixed constant, and globally Lipschitz in \(s\)
with constant at most \(Ce^M\), uniformly in \(\eta\).
In particular, for every \(T\geq1\),
\begin{equation}\label{eq:raj-test-expectation}
 \mathbb E_\nu F(S_n,\sigma^n\omega)
 \leq Ce^{-dM}(A\sqrt n+1)J_n(T)+C\frac{e^M}{T}.
\end{equation}
\end{lemma}
\begin{proof}
By Corollary~\ref{cor:scaled-family},
\(\rho_v(B_r(x))\leq Ce^{ds_v}r^d\) and
\(\diam\supp\rho_v\leq e^{-s_v}\).
Lemma~\ref{lem:energy}, with the upper cutoff endpoint \(\beta_v+B_0+1\), gives
\[
\begin{split}
 \|G_v\|_1
 &\leq\int_{\beta_v-1}^{\beta_v+B_0+1}
             |\widehat{\rho_v}(\xi e^{-s})|^2\,ds\\
 &\leq Ce^{ds_v}\left(\frac{e^{\beta_v+B_0+1}}{|\xi|}\right)^d
 =Ce^{d(B_0+1)}e^{-dM}.
\end{split}
\]
The final equality uses \(s_v+\beta_v=\ell_\xi-M\).
The factor \(e^{d(B_0+1)}\) is fixed and is absorbed into \(C\).

The identity
\[
 g_v(s)=\iint e^{2\pi i\xi e^{-s}(x-y)}\,d\rho_v(x)\,d\rho_v(y)
\]
can be differentiated under the integral, since the support is compact.
It yields
\[
 |g_v'(s)|\leq2\pi|\xi|e^{-s}
       \iint |x-y|\,d\rho_v(x)\,d\rho_v(y)
 \leq2\pi|\xi|e^{-s}e^{-s_v}.
\]
On the support of its cutoff, \(s\geq\beta_v-1\), so this is at most
\[
 2\pi e^{\ell_\xi-\beta_v+1-s_v}=2\pi e^{M+1}.
\]
Together with \(|g_v|\leq1\) and \(\Lip(\chi_0)=1\), this gives
\(\Lip(G_v)\leq1+2\pi e^{M+1}\leq Ce^M\), proving
\eqref{eq:raj-test-norms}.

Fix \(\eta\). The relevant words are again prefixes of \(\eta\).
Their \(s_v\)-values are separated by at least \(D\); hence their centers
\(\beta_v=\ell_\xi-M-s_v\) are also separated by at least \(D\).
Each support interval \([\beta_v-1,\beta_v+B_0+1]\) has length \(B_0+2\).
At any point \(s\), at most
\[
 K_0=2+\left\lceil\frac{B_0+2}{D}\right\rceil
\]
of these intervals contain \(s\). Since \(0\leq G_v\leq1\), \(0\leq F\leq K_0\).
Each summand is absolutely continuous, is zero outside its support, and has
a derivative bounded by \(Ce^M\) almost everywhere. The sum is finite; at
almost every \(s\), at most \(K_0\) nonzero derivatives contribute. Therefore
\[
 |\partial_sF(s,\eta)|\leq K_0Ce^M\quad\text{for almost every }s.
\]
Integrating this derivative over any interval shows that \(F(\cdot,\eta)\)
is globally \(K_0Ce^M\)-Lipschitz, uniformly in \(\eta\).
This reasoning does not bound the Lipschitz constant by the total number of
candidate words.

Apply Lemma~\ref{lem:overlap-testing} with the sets \(C_v\). By
\eqref{eq:raj-count} and \eqref{eq:raj-test-norms},
\[
 \sum_{v\in\mathcal V}\nu(C_v)\|G_v\|_1
 \leq Ce^{-dM}(A\sqrt n+1).
\]
The uniform Lipschitz constant of the combined function gives the smoothing
error \(Ce^M/T\). Substitution proves \eqref{eq:raj-test-expectation}.
\end{proof}

\subsection{The Fourier reduction, including every discarded contribution}

\begin{proposition}[A finite-bandwidth bound for the spatial Fourier transform]
\label{prop:raj-reduction}
For all \(A,M,T\geq1\) and sufficiently large \(|\xi|\) with
\(n\geq n_0(A,M)\) as above, one has
\begin{equation}\label{eq:raj-finite-bound}
\begin{split}
 |\widehat\mu(\xi)|^2\leq{}&
 \frac C{A^2}
 +C e^{-\gamma_{\rm mem}U_n}
 +C e^M e^{-\varepsilon U_n}\\
 &+Ce^{-dM}(A\sqrt n+1)J_n(T)
 +C\frac{e^M}{T},
 \qquad \gamma_{\rm mem}=\frac{|\log\theta|}{D'}>0.
\end{split}
\end{equation}
The constants denoted by \(C\) can be chosen independently of \(A,M,T,n,\xi\).
\end{proposition}
\begin{proof}\leavevmode
\paragraph{An exact partition despite the word-dependent stopping rule.}
For each retained \(w\), subdivide \(C_w\) into the cylinders
\(C_{wv}\), \(v\in\mathcal W(u_w)\). Leave each non-retained length-\(n\) cylinder
\(C_w\) undivided. This is a finite prefix-free partition of \(\Sigma\): distinct
outer words already disagree among their first \(n\) letters, and the stopping
families within each retained cylinder are prefix-free covers.
Using Lemma~\ref{lem:decomposition} and Jensen's inequality on this full
partition gives
\[
\begin{split}
 |\widehat\mu(\xi)|^2\leq{}&
 \sum_{w\notin\mathcal G_n(A)}\nu(C_w)
                  |\widehat{(f_w)_*\mu_w}(\xi)|^2\\
 &+\sum_{w\in\mathcal G_n(A)}\sum_{v\in\mathcal W(u_w)}
   \nu(C_{wv})|\widehat{(f_w\circ f_v)_*\mu_{wv}}(\xi)|^2.
\end{split}
\]
The first sum is at most \(4C_{\rm var}/A^2\) by
Lemma~\ref{lem:raj-candidates}, because the squared Fourier modulus is at most one.

\paragraph{Decoupling the remote outer symbols.}
For every cell in the second sum, \(|v|\geq U_n/D'\).
Lemma~\ref{lem:kernels} gives
\(\|\mu_{wv}-\mu_v\|_{\rm TV}\leq Ce^{-\gamma_{\rm mem}U_n}\).
After applying \(f_w\circ f_v\), the corresponding Fourier transforms differ
by no more than that norm, and their squared moduli differ by at most twice
that amount. The weights of all retained cells sum to at most one, so their
total replacement error is at most \(Ce^{-\gamma_{\rm mem}U_n}\).
After the replacement the cell contribution is
\(|\widehat{(f_w)_*\rho_v}(\xi)|^2\).

\paragraph{Linearization without a frozen-derivative error.}
For each \(\omega\in C_{wv}\), choose
\(y=\pi(\sigma^n\omega)\in f_v(K)\). For \(x\in\supp\rho_v\),
\(|x-y|\leq R(v)\leq e^{-u_w}\).
The chain rule gives \(|f_w'(y)|=e^{-S_n(\omega)}\leq e^{-s_w}\).
By Lemma~\ref{lem:distortion}, the affine map
$A_y(x)=f_w(y)+f_w'(y)(x-y)$ satisfies
$|f_w(x)-A_y(x)|\leq C e^{-s_w}e^{-(1+\varepsilon)u_w}$.
Using $|e^{ia}-e^{ib}|\leq|a-b|$ inside the Fourier integral, the Fourier
transforms of $(f_w)_*\rho_v$ and $(A_y)_*\rho_v$ differ by at most
$C|\xi|e^{-s_w}e^{-(1+\varepsilon)u_w}$.
Their moduli are at most one, so the same bound, with an extra factor two,
holds for their squared moduli. Translation changes only the phase, and
$|\widehat\rho_v(-u)|=|\widehat\rho_v(u)|$ handles negative derivatives.
Since $|f_w'(y)|=e^{-S_n(\omega)}$, this proves, at every such point,
\[
 |\widehat{(f_w)_*\rho_v}(\xi)|^2
 \leq g_v(S_n(\omega))
       +C|\xi|e^{-s_w}e^{-(1+\varepsilon)u_w}.
\]
By \eqref{eq:raj-adaptive-scale}, \(|\xi|e^{-s_w-u_w}=e^M\) exactly. Thus
\[
 |\xi|e^{-s_w}e^{-(1+\varepsilon)u_w}
 =e^Me^{-\varepsilon u_w}\leq e^Me^{-\varepsilon U_n}.
\]
Moreover \eqref{eq:raj-alignment} ensures that
\(\chi_0(S_n(\omega)-\beta_v)=1\), so
\(g_v(S_n(\omega))=G_v(S_n(\omega))\).
These statements hold on each entire retained cell, not only outside an
additional exceptional event.

\paragraph{Enlarging to a nonnegative combined test.}
Integrate the last cellwise inequality and sum it with the cell weights.
Since its left side is constant on the cell, this gives
\[
\begin{split}
 |\widehat\mu(\xi)|^2\leq{}&
 C A^{-2}+Ce^{-\gamma_{\rm mem}U_n}+Ce^Me^{-\varepsilon U_n}\\
 &+\int\sum_{w\in\mathcal G_n(A)}\sum_{v\in\mathcal W(u_w)}
             1_{C_{wv}}(\omega)G_v(S_n(\omega))\,d\nu(\omega).
\end{split}
\]
For any fixed \(\omega\) in a retained outer cylinder, exactly one of the
original stopping cells above it is selected. Its inner word belongs to
\(\mathcal V\) and is a prefix of \(\sigma^n\omega\).
All the functions \(G_v\) are nonnegative. Therefore the integrand is bounded
above pointwise by
\[
 \sum_{v\in\mathcal V}1_{C_v}(\sigma^n\omega)G_v(S_n(\omega))
 =F(S_n(\omega),\sigma^n\omega).
\]
The same upper bound holds on the non-retained cylinders, where the original
integrand is zero. Multiple membership in candidate cylinders is allowed
only in this nonnegative enlargement, and is controlled by
Lemma~\ref{lem:raj-tests}. Applying \eqref{eq:raj-test-expectation} proves
\eqref{eq:raj-finite-bound}.
\end{proof}

\subsection{Proof of the Rajchman theorem and the order of limits}

\begin{proof}[Proof of Theorem~\ref{thm:rajchman}]
Fix \(A,M,T\geq1\). For \(|\xi|\to\infty\), the integer \(n\) in
\eqref{eq:raj-n} tends to infinity, and eventually \(n\geq n_0(A,M)\).
In particular \(U_n\geq\chi n/2\to\infty\). The memory and linearization
errors in \eqref{eq:raj-finite-bound} tend to zero at these fixed \(A,M,T\).
By \AP\ and Corollary~\ref{cor:fixedband},
\[
\begin{split}
 &(A\sqrt n+1)J_n(T)\\
 &\quad\leq C_0(A+n^{-1/2})
        +C_T(A\sqrt n+1)\vartheta_T^n.
\end{split}
\]
Here \(C_0\) is independent of \(T\), and the second term tends to zero for
every fixed \(T\). It follows that, with a constant independent of \(A,M,T\),
\begin{equation}\label{eq:raj-limsup}
 \limsup_{|\xi|\to\infty}|\widehat\mu(\xi)|^2
 \leq C A^{-2}+C A e^{-dM}+C e^M/T.
\end{equation}
The factor \(A\sqrt n+1\) from the number of candidate scales has been balanced
by the \(n^{-1/2}\) factor in the fixed-frequency integral. It does not multiply
the smoothing error, because that error was estimated for the combined function.

Let \(\delta>0\) be arbitrary. First choose a finite \(A\geq1\) so large that
\(CA^{-2}<\delta/3\). With this \(A\) fixed, choose a finite \(M\geq1\) so large
that \(CAe^{-dM}<\delta/3\). With both fixed, choose a finite \(T\geq1\) with
\(Ce^M/T<\delta/3\). The limit superior in \eqref{eq:raj-limsup} was taken
with all three parameters fixed, so that estimate now gives
\[
 \limsup_{|\xi|\to\infty}|\widehat\mu(\xi)|^2\leq\delta.
\]
As \(\delta\) is arbitrary and the squared modulus is nonnegative, its limit
is zero. Taking square roots completes the proof.
\end{proof}

%\begin{remark}[What was used, and what is not a rate claim]\label{rem:raj-scope}
%Aperiodicity is used through Corollary~\ref{cor:fixedband}, hence through the
%positive-variance expansion and the compact-frequency gap. The variance
%bound used to discard outer words requires only the untwisted spectral gap.
%No high-frequency estimate, non-integrability hypothesis, local limit theorem,
%or renewal theorem was invoked in this proof.

%The bandwidth \(T\) is chosen after \(A,M\), but before taking the spatial limit.
%The proof provides no quantitative control on how large \(n\) must be before
%\(C_T(A\sqrt n+1)\vartheta_T^n\) is small when \(T\) is large.
%It therefore proves qualitative decay, not a logarithmic or polynomial rate.
%This lack of a rate in the proof is not itself a counterexample to any proposed
%system-dependent baseline rate. In particular, no assertion about arbitrarily
%slow spatial Fourier decay under \AP\ is being deduced from near-resonances
%of twisted operators.
%\end{remark}

\end{document}